\documentclass[11pt]{article}
\usepackage[T1]{fontenc}
\usepackage[utf8]{inputenc}
\usepackage{lmodern}
\usepackage[a4paper,margin=25mm,headheight=14pt]{geometry}
\usepackage{amsmath,amssymb,amsthm,mathtools}
\usepackage{microtype,booktabs,array,enumitem}
\usepackage{tikz,float}
\usetikzlibrary{arrows.meta}
\usepackage{xurl}
\usepackage[hidelinks,breaklinks]{hyperref}
\usepackage{fancyhdr}
\newif\ifCoherenceAlt
\IfFileExists{accsupp.sty}{\usepackage{accsupp}\CoherenceAlttrue}{}
\newcommand{\AltBegin}[1]{\ifCoherenceAlt\BeginAccSupp{method=escape,Alt={#1}}\fi}
\newcommand{\AltEnd}{\ifCoherenceAlt\EndAccSupp{}\fi}
\allowdisplaybreaks[2]
\numberwithin{equation}{section}
\newtheorem{theorem}{Theorem}[section]
\newtheorem{lemma}[theorem]{Lemma}
\newtheorem{proposition}[theorem]{Proposition}
\newtheorem{corollary}[theorem]{Corollary}
\theoremstyle{definition}
\newtheorem{definition}[theorem]{Definition}
\newtheorem{example}[theorem]{Example}
\theoremstyle{remark}
\newtheorem{remark}[theorem]{Remark}
\newcommand{\id}{\operatorname{id}}
\newcommand{\Sing}{\operatorname{Sing}}
\newcommand{\Sings}{\operatorname{Sing}_{*}}
\newcommand{\Hom}{\operatorname{Hom}}
\newcommand{\Aut}{\operatorname{Aut}}
\newcommand{\Fun}{\operatorname{Fun}}
\newcommand{\Nat}{\operatorname{Nat}}
\newcommand{\PathTwo}{\operatorname{Path2}}
\newcommand{\PathThree}{\operatorname{Path3}}
\newcommand{\Tri}{\operatorname{Tri}}
\newcommand{\cmp}{\operatorname{cmp}}
\newcommand{\wl}{\operatorname{wl}}
\renewcommand{\wr}{\operatorname{wr}}
\newcommand{\ass}{\operatorname{ass}}
\newcommand{\lu}{\operatorname{lu}}
\newcommand{\ru}{\operatorname{ru}}
\newcommand{\ev}{\operatorname{ev}}
\newcommand{\out}{\operatorname{out}}
\newcommand{\dia}{\operatorname{dia}}
\newcommand{\New}{\operatorname{New}}
\newcommand{\EM}{\operatorname{EM}}
\newcommand{\st}{\mathbin{\star}}
\newcommand{\vcomp}{\mathbin{;}}
\newcommand{\FF}{\mathbb{F}}
\newcommand{\UU}{\mathbb{U}}
\newcommand{\trk}{\operatorname{tr}}
\newcommand{\llbracket}{\mathopen{[\![}}
\newcommand{\rrbracket}{\mathclose{]\!]}}
\newcommand{\BB}{\mathcal{B}}
\newcommand{\Asc}{\mathsf{A}}
\newcommand{\Pth}{\mathcal{P}}
\newcommand{\epsb}{\varepsilon}
\newcommand{\bd}{\mathfrak{b}}
\newcommand{\rs}{\varsigma}
\newcommand{\one}{\mathbf{1}}
\newcommand{\cob}{\mathrm{d}}
\newcommand{\Kst}{\mathsf{K}}
\newcommand{\Spc}{\mathcal{S}}
\newcommand{\Tm}{\mathcal{T}}
\newcommand{\val}{\varrho}
\hypersetup{pdftitle={Natural Coherence for Kan Complexes with Chosen Horn Fillers},pdfauthor={Arthur F. Ramos; Daniel O. Martinez-Rivillas; Ruy J. G. B. de Queiroz},pdfsubject={Prescribed boundaries, natural extensions and homotopy tracks}}
\title{\textbf{Natural Coherence for Kan Complexes\\with Chosen Horn Fillers}}
\author{Arthur F. Ramos\textsuperscript{1}\thanks{Corresponding author. Email: \href{mailto:arfreita@microsoft.com}{\texttt{arfreita@microsoft.com}}}
\qquad Daniel O. Mart\'{i}nez-Rivillas\textsuperscript{2}\\[0.25em]
Ruy J.\ G.\ B.\ de Queiroz\textsuperscript{3}\\[0.8em]
{\small \textsuperscript{1}Microsoft, Tampa, Florida 33625-2423, USA}\\[0.15em]
{\small \textsuperscript{2}Departamento de Matem\'{a}ticas, Universidad Militar Nueva Granada (UMNG),}\\
{\small Cajic\'{a}, Cundinamarca 250247, Colombia}\\[0.15em]
{\small \textsuperscript{3}Centro de Inform\'{a}tica (CIn), Universidade Federal de Pernambuco (UFPE),}\\
{\small Recife, Pernambuco 50670-901, Brazil}}
\date{14 December 2026}
\begin{document}
\maketitle

\begin{abstract}
Let $A$ be a weakly contractible simplicial set. For every uniform
boundary on inputs $A\to K$ in Kan complexes with chosen horn fillers,
the simplicial set of extensions natural in all filler-preserving maps
is contractible. For arbitrary $A$, evaluation in the free algebraic
Kan complex on $A$ identifies the obstruction to extension with the
homotopy class of one sphere map. We give a finite horn construction
for the comparison of mixed whiskerings, the pentagon and the
contraction of its specified front face. With the fillers fixed, we
compute the path tracks of these operations and characterize when two
routes with prescribed leaf actions admit a single comparison
tetrahedron. We apply the calculation to higher $\lambda$-models and
show that the endomorphism-space condition in the definition of a
homotopy partial order forces the core to have trivial positive
homotopy groups. Thus the same Kan complex cannot carry both the
order structure and the higher homotopy attributed to $\Kst_\infty$
under the definitions examined here.
\end{abstract}



\section{Introduction}\label{sec:intro}

A horn filler supplies a missing face. In a coherence problem that
face may already be prescribed. For instance, whiskering a triangle
on the left and then on the right gives a particular triangle. Reversing
the order and adjusting the brackets gives another. We want a
tetrahedron with these two faces and two specified degeneracies, and
we want every map preserving the chosen horn fillers to preserve the
tetrahedron as well.

Call a simplicial set with a specified filler for every horn a
\emph{chosen Kan complex}, and call maps preserving those fillers
\emph{strict}. Write $\FF\dashv\UU$ for the free and forgetful
functors. An input of shape $A$ in $K$ is a map $x:A\to\UU K$.
A uniform boundary assigns a map $\partial\Delta^n\to\UU K$ to each
input, naturally in strict maps. Equivalently it is one map
$\bd:\partial\Delta^n\to X_A$, where $X_A=\UU\FF A$. Indeed $x$
extends uniquely to a strict map $\bar x:\FF A\to K$, and the
boundary at $x$ must be $\UU\bar x\circ\bd$.

\begin{theorem}[Prescribed boundaries]\label{thm:main}
Let $n\geq1$. For a uniform boundary $\bd$ on a weakly contractible
shape $A$, the simplicial set $\Nat(\bd)$ of strict natural extensions,
with all parameters fixing the boundary, is a contractible Kan complex.
For arbitrary $A$, evaluation at the unit $A\to X_A$ gives an isomorphism
\[
 \Nat(\bd)\cong
 \Fun(\Delta^n,X_A)\times_{\Fun(\partial\Delta^n,X_A)}\{\bd\}.
\]
This fiber is nonempty precisely when the two vertices lie in the same
component for $n=1$, or when $|\bd|:S^{n-1}\to |X_A|$ is null-homotopic
for $n\geq2$. In the latter dimensions every uniform boundary extends
if and only if $\pi_{n-1}(|A|,a)=0$ at every base point $a$.
\end{theorem}

The free object and the weak equivalence $A\to X_A$ are due to
Nikolaus \cite[Proposition~2.2 and Theorem~3.2(1)]{nikolaus}.
The additional question here concerns a \emph{complete} boundary in
that object. Yoneda's lemma identifies its extensions in every
parameter degree. The Kan lifting property then computes the fiber
(Theorem~\ref{thm:principle} and Corollary~\ref{cor:obstruction}).
For example, on a circle every tetrahedral boundary extends, although
a triangular one can fail to extend (Example~\ref{ex:loop-shape}).
If one allows all simplicial maps between Kan complexes, even the
choice of a composition triangle is impossible in general
(Proposition~\ref{prop:no-choice}).

In \emph{Recursive Completion in Higher $\lambda$-Models}
\cite[Definition~6.1]{recursive}, we assumed two families of
$3$-cells, which we called \emph{front seeds}. One compares the
two orders of whiskering in the opening example. The other contracts
the inner-right-front face of the pentagon to the identity $2$-cell
on $q\st(r\st s)$ before left whiskering by $p$. From these two
families we derived the associator and pentagon comparisons on
interpreted reduction sequences \cite[Theorem~6.8]{recursive}.
In \cite[Remark~6.9]{recursive} we asked whether the bare extensional
Kan interface already supplies the two front seeds.

For the boundaries specified in Section~\ref{sec:recipes}, we construct
both witnesses from the chosen horn fillers alone. They are strictly
natural in filler-preserving maps, and for each boundary the space of
natural choices is contractible. The edge $q\st(r\st s)$ does not by itself determine
which loop $F$ to contract. To apply the result to the earlier Lean
definitions, we must check that the front loop, the bracketing,
the missing-face indices and the filler conventions agree
(Appendix~\ref{app:lean}). We write $\partial$ for the ordered list
of faces.

\begin{theorem}[Mixed whiskering and the pentagon]\label{thm:natural-seeds}
The following boundaries admit strictly natural tetrahedra, and in
each case the natural choices form a contractible Kan complex.
\begin{enumerate}[label=\textup{(\roman*)},leftmargin=2.4em,itemsep=0.1em]
\item the comparison of mixed whiskerings in \eqref{eq:seed-boundaries},
\item the contraction of the chosen front face in \eqref{eq:front-input},
\item the short and long pentagon routes in
 \eqref{eq:pentagon-short} and \eqref{eq:pentagon-long}, with boundary
 $(\varepsilon_y,\pi_{\mathrm l},\pi_{\mathrm s},\rho_{P_0})$.
\end{enumerate}
Each witness uses only finitely many chosen horn fillings through dimension four.
\end{theorem}

The input shapes are a pinched triangle with two attached intervals
and the four-edge spine. Both can be built from a vertex by attaching
horns. Proposition~\ref{prop:cone} uses that presentation to construct
the witnesses. Appendix~\ref{app:conversion} converts a pentagon witness
to a front contraction and conversely by explicit four-dimensional horns.

For a fixed filler function there is a second question. Which pastings
in a given $K$ admit a comparison with exactly the prescribed faces?
Section~\ref{sec:reflection} reduces this to equality of tracks, that
is, homotopy classes of path homotopies relative to the entire square
boundary. Theorem~\ref{thm:constructors} computes the tracks of the
chosen operations. Theorem~\ref{thm:unital-routes} separates changes of
brackets and units from the actions on individual leaves. It recovers
structural coherence \cite{leinster} and gives a criterion even for
routes with different leaf actions. The same formulas give a
bigroupoid on the actual edges of $K$
(Theorem~\ref{thm:fixed-bigroupoid}) and describe how it changes with
the fillers (Proposition~\ref{prop:gauge}).

Section~\ref{sec:pi2} explains why contractibility of natural choices
allows inequivalent pointwise choices. Section~\ref{sec:models} applies
this distinction to vertex interpretations of $\lambda$-terms and
examines the homotopy groups of the core in the definition used for
$\Kst_\infty$ in \cite{kinfty}. Appendix~\ref{app:kleisli} treats the
separate Kleisli argument of \cite{domain-equations}.

\paragraph{Chosen lifts and natural operations.}
Nikolaus's construction uses the idea of attaching a filler just once
for each lifting problem \cite[pp.~4--6]{nikolaus}, in the tradition
of the algebraic small object argument \cite{garner-soa,riehl-awfs}.
Uniform fibrations impose naturality on lifting operations in a
diagram of generators \cite{gambino-sattler}. Effective Kan fibrations
carry additional structure \cite{vdberg-faber}. Here the original
horn choices are arbitrary. We ask for naturality of the operations
derived from them as the input varies along strict maps. Our general
argument uses classical simplicial homotopy theory. The finite
construction uses only the chosen operations.

\section{Free objects and uniform boundaries}\label{sec:principle}

We work in a fixed universe with the Kan--Quillen model structure on
simplicial sets. Cofibrations are monomorphisms, and the fibrant objects
are Kan complexes \cite[Theorem~I.11.3]{goerss-jardine}. We write
$\Fun(B,X)$ for the simplicial function complex, with $m$-simplices
the maps $B\times\Delta^m\to X$.

\subsection{Chosen extensions and free objects}\label{sub:free}

\begin{definition}[Algebras for a family of extension problems]\label{def:algebras}
Let $\mathcal J=(j_i\colon Y_i\hookrightarrow Z_i)_{i\in\mathcal I}$ be
a family of monomorphisms of simplicial sets, indexed by a set
$\mathcal I$, each of which is a weak equivalence. A
\emph{$\mathcal J$-algebra} is a simplicial set $K$ together with a
chosen map $\Phi_i(h)\colon Z_i\to K$ with $\Phi_i(h)\circ j_i=h$, for
every $i\in\mathcal I$ and every map $h\colon Y_i\to K$. A simplicial
map $f\colon K\to K'$ between $\mathcal J$-algebras is \emph{strict} if
$f\circ\Phi_i(h)=\Phi'_i(f\circ h)$ for all $i$ and $h$. We write $\UU$
for the forgetful functor from $\mathcal J$-algebras and strict maps to
simplicial sets. The family is \emph{of Kan type} if the underlying
simplicial set of every $\mathcal J$-algebra is a Kan complex.
\end{definition}

\begin{example}[Three families]\label{ex:families}
\emph{(a) Horns.} Let $\mathcal J$ consist of the horn inclusions
$\Lambda^n_k\hookrightarrow\Delta^n$ for $n\geq1$ and $0\leq k\leq n$.
A $\mathcal J$-algebra is a chosen Kan complex with its filler
function $\Phi$, and a strict map is a map preserving the chosen
fillers. These are the algebraic Kan complexes of
\cite[Definition~3.1]{nikolaus}.

\emph{(b) Several filler functions.} Let $\mathcal L$ be a nonempty set
and take one copy of each horn inclusion for each $l\in\mathcal L$. A
$\mathcal J$-algebra is a simplicial set with a family
$(\Phi^l)_{l\in\mathcal L}$ of filler functions, and a strict map
preserves each of them.

\emph{(c) Decorated horns.} For each $n\geq1$ fix a set $\mathcal E_n$,
possibly empty, put $\mathrm{Dec}_n=\coprod_{\mathcal E_n}\Delta^{n-1}$,
and let $\mathcal J$ consist of the inclusions
\[
 \Lambda^n_k\amalg\mathrm{Dec}_n\ \hookrightarrow\
 \Delta^n\amalg\mathrm{Dec}_n ,\qquad n\geq1,\quad 0\leq k\leq n .
\]
A map from the domain into $K$ is a horn in $K$ together with a family
of $(n-1)$-simplices of $K$ indexed by $\mathcal E_n$, which we call
its \emph{extra facets}. The chosen extension adds a filler of the
horn, and this filler may depend on the extra facets.

In all three cases the maps are monomorphisms and weak equivalences,
and the family is of Kan type. This is clear for (a) and (b). For (c),
a horn of dimension $n\geq1$ has at least one face, and repeating that
face at every index of $\mathcal E_n$ gives a decorated horn, whose
chosen extension restricts to a filler of the given horn.
\end{example}

\begin{proposition}[Free algebras]\label{prop:free}
For every family $\mathcal J$ as in Definition~\ref{def:algebras} the
forgetful functor $\UU$ has a left adjoint $\FF$. For every simplicial
set $A$ the unit $\iota_A\colon A\to\UU\FF A$ is a monomorphism and a
weak equivalence.
\end{proposition}
\begin{proof}
Choose a regular cardinal $\kappa$ larger than the number of
nondegenerate simplices of every $Y_i$. If every $Y_i$ has finitely
many nondegenerate simplices, $\kappa=\omega$ will do. Fix $A$. We
define simplicial sets $X_\alpha$ for $\alpha\leq\kappa$, with
inclusions $X_\beta\subseteq X_\alpha$ for $\beta\leq\alpha$, by
recursion on $\alpha$. Put $X_0=A$, and
$X_\lambda=\bigcup_{\alpha<\lambda}X_\alpha$ for a limit ordinal
$\lambda\leq\kappa$. Let $\alpha<\kappa$ and suppose that $X_\beta$ is
defined for all $\beta\leq\alpha$. Let $\New_\alpha$ be the set of
pairs $(i,h)$, with $i\in\mathcal I$ and $h\colon Y_i\to X_\alpha$,
such that the image of $h$ is contained in no $X_\beta$ with
$\beta<\alpha$. Define $X_{\alpha+1}$ as the pushout
\[
 X_{\alpha+1}=X_\alpha\ \amalg_{\,\coprod Y_i}\ \coprod Z_i
\]
of the map $\coprod Y_i\to X_\alpha$ with components $h$ along the map
$\coprod j_i\colon\coprod Y_i\to\coprod Z_i$, where both coproducts are
indexed by $(i,h)\in\New_\alpha$. Write
$z_{i,h}\colon Z_i\to X_{\alpha+1}$ for the structure map of the summand
indexed by $(i,h)$, so that $z_{i,h}\circ j_i=h$.

The monomorphisms that are weak equivalences are the maps with the left
lifting property against all Kan fibrations
\cite[Theorem~I.11.3]{goerss-jardine}, so this class is closed
under coproducts, pushouts and transfinite composition. Hence
$X_\alpha\to X_{\alpha+1}$ belongs to it, we regard it as an inclusion,
and every inclusion $X_\beta\subseteq X_\alpha$ is a monomorphism and a
weak equivalence. In particular this holds for
$\iota_A\colon A=X_0\subseteq X_\kappa$.

\emph{The algebra structure.} Let $h\colon Y_i\to X_\kappa$. Each
nondegenerate simplex of $Y_i$ is sent into some $X_\alpha$ with
$\alpha<\kappa$. There are fewer than $\kappa$ such simplices and
$\kappa$ is regular, so one $\alpha<\kappa$ serves for all of them, and
then the image of $h$ lies in the subcomplex $X_\alpha$. Let $\alpha(h)$
be the least such ordinal. Then $(i,h)\in\New_{\alpha(h)}$, and
conversely $\New_\alpha$ consists of the pairs $(i,h)$ with
$\alpha(h)=\alpha$. Put
\[
 \Phi_i(h)=z_{i,h}\colon Z_i\to X_{\alpha(h)+1}\subseteq X_\kappa .
\]
This makes $X_\kappa$ a $\mathcal J$-algebra, which we call $\FF A$.

\emph{The universal property.} Let $K$ be a $\mathcal J$-algebra with
structure $\Phi^K$ and let $x\colon A\to\UU K$. Define maps
$x_\alpha\colon X_\alpha\to K$, compatible with the inclusions, by
recursion. Put $x_0=x$ and take unions at limit ordinals. The map
$x_{\alpha+1}$ is $x_\alpha$ on $X_\alpha$ and
$\Phi^K_i(x_\alpha\circ h)$ on the summand $Z_i$ indexed by
$(i,h)\in\New_\alpha$. These agree on $Y_i$, because
$\Phi^K_i(x_\alpha\circ h)\circ j_i=x_\alpha\circ h$. Put
$\bar x=x_\kappa$, so that $\bar x\circ\iota_A=x$. For
$h\colon Y_i\to X_\kappa$ and $\alpha=\alpha(h)$ we get
\[
 \bar x\circ\Phi_i(h)=x_{\alpha+1}\circ z_{i,h}
 =\Phi^K_i(x_\alpha\circ h)=\Phi^K_i(\bar x\circ h),
\]
so $\bar x$ is strict. Conversely let $g\colon\FF A\to K$ be a strict
map with $g\circ\iota_A=x$. Then $g|_{X_\alpha}=x_\alpha$ for all
$\alpha$, by induction. This is clear for $\alpha=0$ and at limit
ordinals, and on the summand of $X_{\alpha+1}$ indexed by $(i,h)$ we
have
\[
 g\circ z_{i,h}=g\circ\Phi_i(h)=\Phi^K_i(g\circ h)
 =\Phi^K_i(x_\alpha\circ h)=x_{\alpha+1}\circ z_{i,h}.
\]
Thus $\bar x$ is the unique strict map extending $x$ along $\iota_A$.
This is the universal property of a left adjoint with unit $\iota_A$.
\end{proof}

This is the construction of \cite[Definition~2.1 and
Proposition~2.2, pp.~4--6]{nikolaus}. Nikolaus assumes a cofibrantly
generated model category with monic trivial cofibrations and a set of
trivial cofibrations with small domains detecting fibrant objects by
extension. He explicitly allows a regular smallness cardinal beyond
$\omega$. In simplicial sets the first hypotheses hold, and for a
family of Kan type the last holds as well. Every Kan complex extends
along each $j_i$, and conversely one can choose extensions for the
set of all problems and apply Definition~\ref{def:algebras}. The proof
above spells out the indexing by labels and the limit stages for
decorated horns. The adjunction itself needs no detection hypothesis.
For ordinary horns see also \cite[Definition~3.1 and
Theorem~3.2(1), pp.~16--17]{nikolaus}. We use no transferred model
structure on the algebras.

\subsection{Uniform boundaries}

Fix a family $\mathcal J$ of Kan type. We use the generality of
Definition~\ref{def:algebras} to compare several choices of fillers
in Corollary~\ref{cor:gauge-natural} and to allow extra facets in
Corollary~\ref{cor:decorated}.

\begin{definition}[Uniform boundaries and natural fillers]\label{def:recipe}
Let $A$ be a simplicial set, the \emph{input shape}. An \emph{input} in
a $\mathcal J$-algebra $K$ is a map $x\colon A\to\UU K$, and
$\bar x\colon\FF A\to K$ denotes its strict extension, so that
$\UU\bar x\circ\iota_A=x$. A \emph{uniform boundary} of dimension
$n\geq1$ on $A$ is a map $\bd\colon\partial\Delta^n\to\UU\FF A$. Its
\emph{value} at $(K,x)$ is
\[
 \bd(K,x)=\UU\bar x\circ\bd\colon\partial\Delta^n\to\UU K .
\]
A \emph{natural filler} of $\bd$ assigns to every $\mathcal J$-algebra
$K$ and every input $x$ a map $\omega(K,x)\colon\Delta^n\to\UU K$ such
that
\[
 \omega(K,x)|_{\partial\Delta^n}=\bd(K,x),\qquad
 \UU f\circ\omega(K,x)=\omega(K',\UU f\circ x)
\]
for every strict map $f\colon K\to K'$. For $m\geq0$, an $m$-simplex of
natural fillers assigns to every $(K,x)$ a map
$\omega(K,x)\colon\Delta^n\times\Delta^m\to\UU K$ that restricts to
$\bd(K,x)\circ\mathrm{pr}_1$ on $\partial\Delta^n\times\Delta^m$ and
satisfies the same naturality condition. Simplicial operators act on
the factor $\Delta^m$. We write $\Nat(\bd)$ for the resulting
simplicial set.
\end{definition}

In this paper naturality of a filler always refers to strict maps.
A recipe in faces, degeneracies and chosen extensions gives a uniform
boundary when every extension problem it poses and the final boundary
are compatible on the universal input $\iota_A$. Compatibility has to
be checked there, because an equality that happens to hold for one
filler function need not hold universally
(Example~\ref{ex:nonzero-unitor}).

\begin{theorem}[Natural extensions for a family of Kan type]\label{thm:principle}
Let $\mathcal J$ be of Kan type and let $\bd$ be a uniform boundary of dimension $n$ on a shape $A$.
Evaluation at the universal input $(\FF A,\iota_A)$ is an isomorphism
of simplicial sets from $\Nat(\bd)$ to the fiber
\[
 \mathcal W_{\bd}=
 \Fun(\Delta^n,\UU\FF A)
 \mathbin{\times}_{\Fun(\partial\Delta^n,\UU\FF A)}
 \{\bd\},
\]
which is a Kan complex. If $A$ is weakly contractible,
$\mathcal W_{\bd}$ is a contractible Kan complex. In particular $\bd$
then has a natural filler.
\end{theorem}
\begin{proof}
Let $\omega$ be an $m$-simplex of natural fillers and let
$\hat\omega=\omega(\FF A,\iota_A)$, a map
$\Delta^n\times\Delta^m\to\UU\FF A$ that restricts to
$\bd\circ\mathrm{pr}_1$ on $\partial\Delta^n\times\Delta^m$. For an
input $x$ in $K$ the map $\bar x$ is strict and
$\UU\bar x\circ\iota_A=x$, so naturality forces
$\omega(K,x)=\UU\bar x\circ\hat\omega$. Conversely, for every map
$\hat\omega$ with this restriction the formula
$\omega(K,x)=\UU\bar x\circ\hat\omega$ defines an $m$-simplex of
natural fillers. It has the required restriction by the definition of
$\bd(K,x)$, and it is natural because
$\overline{\UU f\circ x}=f\circ\bar x$ for a strict map $f$. Both
constructions commute with the simplicial operators on $\Delta^m$.
This proves the identification for arbitrary $A$. In particular the
collection of natural families is small up to this identification, even
if we initially take families in a larger universe. Since $\UU\FF A$ is
a Kan complex, restriction along the boundary inclusion is a Kan
fibration \cite[Tag~00TM]{kerodon}, so its fiber $\mathcal W_{\bd}$ is
a Kan complex, possibly empty.

Now suppose that $A$ is weakly contractible. By
Proposition~\ref{prop:free} the Kan complex $\UU\FF A$ is weakly
contractible, so $\UU\FF A\to\Delta^0$ is a trivial Kan fibration. A
lifting problem for $\partial\Delta^m\hookrightarrow\Delta^m$ in
$\mathcal W_{\bd}$ asks for an extension into $\UU\FF A$ along
\[
 (\Delta^n\times\partial\Delta^m)\cup
 (\partial\Delta^n\times\Delta^m)\ \hookrightarrow\ \Delta^n\times\Delta^m .
\]
This is a monomorphism, so an extension exists
\cite[Tag~006Y]{kerodon}. The case $m=0$ gives existence, and all $m$
together show that $\mathcal W_{\bd}\to\Delta^0$ is a trivial Kan
fibration.
\end{proof}

\begin{corollary}[The obstruction in each dimension]\label{cor:obstruction}
Let $A$ be any simplicial set and let $\bd$ be a uniform boundary of dimension
$n$ on $A$. For $n=1$ a natural filler exists exactly when the two
vertices of $\bd$ lie in the same component of $\UU\FF A$. For
$n\geq2$ it exists exactly when
$|\bd|\colon S^{n-1}\to|\UU\FF A|$ is null-homotopic. For $n\geq2$,
\emph{every} uniform boundary of dimension $n$ on $A$ has a natural
filler if and only if every component of $|A|$ has vanishing
$\pi_{n-1}$.
\end{corollary}
\begin{proof}
Write $X=\UU\FF A$. By Theorem~\ref{thm:principle} a natural filler
exists exactly when $\bd$ extends to $\Delta^n$. Restriction
$\Fun(\Delta^n,X)\to\Fun(\partial\Delta^n,X)$ is a Kan fibration
\cite[Tag~00TM]{kerodon}. Its image on components consists exactly of
the components containing constant maps. Indeed, one can contract
$\Delta^n$ to a vertex, and conversely a homotopy from a constant
boundary to $\bd$ lifts from the constant filler. The
realization--singular comparison for a Kan target identifies these
components with ordinary homotopy classes of sphere maps
\cite[Proposition~3.6.5.2, Tag~0149]{kerodon}. For $n=1$ this is the
common-component criterion, and for $n\geq2$ a based sphere is freely
null-homotopic exactly when its based class is zero. This proves the
first two assertions. For the last assertion, the same
comparison is surjective on components for $X$ Kan. Thus every
continuous sphere map is freely homotopic to the realization of a map
$\partial\Delta^n\to X$, which by definition is a uniform boundary.
A change of base point along a free homotopy transports a based class
by an isomorphism, so a nonzero class cannot become zero this way.
Finally, the unit $A\to X$ is a weak equivalence, so the
condition on $X$ is the stated condition on $|A|$.
\end{proof}

Taking $\mathcal J$ to be the horn family proves
Theorem~\ref{thm:main}. In particular, the sole obstruction to filling
all tetrahedral boundaries lies in $\pi_2$ of the input components.

\begin{corollary}[The space of choices when an extension exists]\label{cor:loops}
Let $X=\UU\FF A$. If $\Nat(\bd)$ is nonempty and $v$ is the image
of vertex $0$ under $\bd$, then $\Nat(\bd)$ is homotopy equivalent to
the based mapping complex
$\Fun_*(\Delta^n/\partial\Delta^n,(X,v))$, a model for $\Omega^n_v X$.
The equivalence need not be canonical.
\end{corollary}
\begin{proof}
Choose an extension and contract its domain to vertex $0$. Restriction
gives a path between $\bd$ and the constant boundary at $v$.
Pull the restriction fibration of Theorem~\ref{thm:principle} back
along this path to a fibration $E\to\Delta^1$. Evaluation of its
simplicial set of sections at either endpoint is a trivial fibration
onto the corresponding fiber. Indeed, a lifting problem against
$\partial\Delta^m\hookrightarrow\Delta^m$ asks for a lift into $E$
over $\Delta^1$ along
\[
 (\partial\Delta^m\times\Delta^1)\cup
 (\Delta^m\times\{i\})\hookrightarrow\Delta^m\times\Delta^1,
 \qquad i=0,1.
\]
This is a trivial cofibration by the simplicial model axiom
\cite[Proposition~I.11.5]{goerss-jardine}. The two fibers are thus
homotopy equivalent, and the one at the constant boundary is the
displayed based mapping complex by the quotient property.
\end{proof}

\begin{example}[A boundary on a circle]\label{ex:loop-shape}
Take $A=\Delta^1/\partial\Delta^1$ with vertex $a$ and loop $\ell$.
The triangle boundary with faces $(d_0,d_1,d_2)=(s_0a,s_0a,\ell)$ is
uniform. Send $\ell$ to a degree-one loop in $\Sing S^1$. A filler
would contract this loop, so this boundary has no natural filler. Yet
every uniform tetrahedral boundary on this same shape has a natural
filler, since $\pi_2(S^1)=0$. In contrast, take $A=\Delta^3/\partial\Delta^3$
and the constant tetrahedral boundary at its generating vertex.
It extends, but Corollary~\ref{cor:loops} identifies the components
of the choice space with $\pi_3(S^3)\cong\mathbb Z$.
\end{example}

\begin{proposition}[Why maps must preserve the choices]\label{prop:no-choice}
For an inclusion $i:A\hookrightarrow B$, extensions of every $A\to K$
to $B\to K$ natural in \emph{all} maps of ordinary Kan complexes exist
if and only if $i$ has a simplicial retraction. In particular there is
no such operation for $\Lambda^2_1\hookrightarrow\Delta^2$.
\end{proposition}
\begin{proof}
If $i$ has a retraction, precomposing with it is such an operation.
Conversely, let $\iota_A\colon A\hookrightarrow\UU\FF A$ be the unit for
the family of horn inclusions, write $X=\UU\FF A$, and extend $\iota_A$
by the proposed operation to $h:B\to X$. Embed the pushout
$X\amalg_A X$ in a Kan complex by another such unit. The two resulting
maps out of $X$ agree on $A$, so naturality makes them agree on $h$.
Their equalizer is exactly $\iota_A(A)$, degree by degree, because the
two copies of $X$ in the pushout meet in $A$. So $h$ factors through
$\iota_A$, and the factorization is a retraction of $i$. For the last
assertion, the inner $2$-horn contains no edge from $0$ to $2$ to which
a retraction could send the diagonal.
\end{proof}

\subsection{A finite construction by coning}\label{sub:cone}

Write $CB=\Delta^0\star B$ for the simplicial cone with the apex
first. Here $\star$ denotes join. A cone on a map $b:B\to K$ is an
extension over $CB$. The following procedure takes a boundary given
by a finite recipe and returns an actual simplex. It requires no test
for equality of simplices in the target.

\begin{proposition}[Coning the recipe]\label{prop:cone}
Suppose $A$ is presented by finitely many pushouts of horn inclusions
starting at a vertex. In the ordinary horn family, every uniform
boundary on $A$ has a strict natural filler obtained by finitely many
chosen horn fillings, faces and degeneracies.
\end{proposition}
\begin{proof}
We give the recursion first on an arbitrary finite sequence of horn
attachments starting at a vertex. Given a map from the last stage
to $K$, send the apex to the image of the initial vertex
and the initial cone edge to its degeneracy. Suppose we have coned
the map through the previous stage. For an attachment of
$\Delta^k$ along $\Lambda^k_j$, let $z$ be the image of its top simplex.
On $C\Delta^k=\Delta^{k+1}$ the known faces are
\[
 D_0=z,\qquad D_{i+1}=\text{the previously assigned cone on }d_i z
 \quad(0\leq i\leq k,\ i\ne j).
\]
Here the cone is taken on the attaching face in the domain, even if
several faces have the same image in $K$. The faces agree because the
previous cone restricts to the original map on its base. Use the chosen
filler missing face $j+1$. This extends the cone since
\[
 \Delta^k\cup_{\Lambda^k_j} C\Lambda^k_j
     =\Lambda^{k+1}_{j+1}\subset C\Delta^k.
\]
Indeed the base is face $0$ and coning shifts every face index by one.
The extension glues along the coned attaching map, also for noninjective
attaching maps. In each degree the cone consists of the base, the
constant simplex at the apex and copies of lower degrees of the base
indexed by the number of initial apex vertices. Hence coning preserves
pushouts.

Now represent $\bd$ in a finite part $B$ of $X_A$ built by attaching
horns to $A$. Such a part exists by the construction of
Proposition~\ref{prop:free} with $\kappa=\omega$. Take the finitely
many cells containing the prescribed faces, include the cells needed
for their attaching horns and repeat. Each dependency goes down a
stage and each horn has finitely many faces. Order these cells by stage.
For a boundary specified by a recipe one may simply retain each free
cell used in evaluating that recipe at the unit, identifying repeated
uses of the same free cell.

For input $x$ cone the restriction of $\UU\bar x$ to $B$ by this
recursion. Pull the cone back along $C\bd:C\partial\Delta^n\to CB$.
This gives a horn $H:\Lambda^{n+1}_0\to K$. Return
\begin{equation}\label{eq:cone-output}
                  \omega(K,x)=d_0\Phi(H).
\end{equation}
Indeed $d_i d_0\Phi(H)=d_0d_{i+1}\Phi(H)$ is the $i$th prescribed
face, obtained by deleting the apex. The finite presentation is fixed before
evaluation in $K$, and strict maps commute with every step. In particular, for
a recipe using only horns of dimensions at most $n$ on a shape
presented by horns of dimensions at most $n$, this construction needs
no horn of dimension greater than $n+1$.
\end{proof}

\begin{remark}[Search for other finite shapes]\label{rem:classical}
The proof of Theorem~\ref{thm:principle} uses the classical fact that a
weakly contractible Kan complex has the right lifting property against
all monomorphisms. A natural filler is nevertheless a single datum, an
$n$-simplex of $\UU\FF A$ with boundary $\bd$, and for the family of
horn inclusions one can search for it. Let $A$ be given by finite tables of its nondegenerate
simplices and their faces and take $\kappa=\omega$ in the proof of
Proposition~\ref{prop:free}, so that
$\UU\FF A=\bigcup_{r<\omega}X_r$.

Each $X_r$ has finitely many simplices in each degree, by induction on
$r$. Indeed, the pushout defining $X_{r+1}$ adds, for each new horn
$\Lambda^k_j\to X_r$, the simplices of $\Delta^k$ outside $\Lambda^k_j$.
These have degree at least $k-1$, so only the horns of dimension at
most $d+1$ contribute to degrees up to $d$, and there are finitely many
of them because a horn of dimension $k$ is a list of $k$ simplices of
degree $k-1$. The same description names the simplices of $X_{r+1}$. A
simplex is either a simplex of $X_r$ or a pair consisting of a new horn
and a simplex of $\Delta^k$ outside it, and a simplicial operator
applied to such a pair gives a pair of the same kind or a simplex of
the horn, which is evaluated in $X_r$. Equality of simplices and the
action of faces are therefore decidable. At stage zero every horn is
new. For $r>0$ a horn is new exactly when one of its specified faces
lies outside $X_{r-1}$. Thus computing $X_{r+1}$ through degree $d$
requires $X_r$ only through degree $d$.

If $\bd$ is given by simplices of some $X_r$, one can thus list the
$n$-simplices of $X_r,X_{r+1},\ldots$ and test each for boundary $\bd$.
For weakly contractible $A$, Theorem~\ref{thm:principle} guarantees
termination. The witnesses below use Proposition~\ref{prop:cone}
directly.
\end{remark}

\section{Mixed whiskering and the pentagon}\label{sec:recipes}

We now use ordinary horn inclusions. Fix a chosen Kan complex $K$ with
filler function $\Phi$ and write $d_i,s_i$ for its faces and degeneracies.
An edge $p:a\to b$ satisfies $d_1p=a$ and $d_0p=b$. Put
$e_b=s_0b$, $\rho_p=s_1p$, and $\varepsilon_b=s_1s_0b$.

Composition of tracks is written in execution order, so
$f\vcomp g$ means first $f$, then $g$. We use the same notation for a
chosen vertical composite of simplicial $2$-cells, and the
interpretation symbol $J$ distinguishes the two meanings when necessary.

\begin{definition}[Triangles and higher paths]\label{def:cells}
A triangle $\tau\in\Tri(p,m,q)$, for $p:a\to b$, $q:b\to c$, and
$m:a\to c$, is a $2$-simplex with
\[
 (d_0\tau,d_1\tau,d_2\tau)=(q,m,p).
\]
The arguments of $\Tri$ are the edges $01$, $02$ and $12$, that is,
the faces $d_2$, $d_1$ and $d_0$ in this order. Every other ordered
list of faces in this paper, such as a boundary, uses the face order
$(d_0,d_1,\ldots)$.
For parallel edges $p,q:a\to b$, a cell $\eta\in\PathTwo_K(p,q)$,
also written $\eta:p\Rightarrow q$, has
\begin{equation}\label{eq:path2}
 (d_0\eta,d_1\eta,d_2\eta)=(e_b,q,p).
\end{equation}
For parallel $\eta,\theta\in\PathTwo_K(p,q)$, a cell
$\Xi\in\PathThree_K(\eta,\theta)$ has
\begin{equation}\label{eq:path3}
 (d_0\Xi,d_1\Xi,d_2\Xi,d_3\Xi)
       =(\varepsilon_b,\theta,\eta,\rho_p).
\end{equation}
We write $\eta\simeq_3\theta$ for the existence of such a simplex.
\end{definition}

The last face in \eqref{eq:path3} is the degeneracy of the \emph{source edge}.

\subsection{Composition and comparison}

For composable edges $p$ and $q$, let $\tau_{p,q}$ be the chosen filler
of the $2$-horn with faces $d_0=q$ and $d_2=p$, and define
$p\st q=d_1\tau_{p,q}$, so that $\tau_{p,q}\in\Tri(p,p\st q,q)$.

For $\tau_1\in\Tri(p,m,q)$ and $\tau_2\in\Tri(p,n,q)$, fill the
$3$-horn missing face $1$ with prescribed faces
\begin{equation}\label{eq:comparison-horn}
 D_0=\rho_q,\qquad D_2=\tau_2,\qquad D_3=\tau_1.
\end{equation}
Its missing face is a cell
$\cmp(\tau_1,\tau_2):m\Rightarrow n$. This operation compares two
triangles with the same outer edges, whose middle edges may differ.

For $\eta:p\Rightarrow q$ and $\theta:q\Rightarrow r$, define
$\eta\vcomp\theta$ as face $2$ of the chosen $3$-horn filler with
\[
 D_0=\varepsilon_b,\qquad D_1=\theta,\qquad D_3=\eta.
\]
Define $\eta^{-1}:q\Rightarrow p$ as face $1$ of the filler with
$D_0=\varepsilon_b$, $D_2=\rho_p$, and $D_3=\eta$.
The identity $2$-cell on $p$ is $\rho_p$.

\subsection{Whiskering and the associator}

Let $\eta:p\Rightarrow q$, with $p,q:a\to b$. For $r:a'\to a$, define
$\wl(r,\eta)$ as the missing face $1$ of the horn
\begin{equation}\label{eq:wl-horn}
 D_0=\eta,\qquad D_2=\tau_{r,q},\qquad D_3=\tau_{r,p}.
\end{equation}
This is a cell $r\st p\Rightarrow r\st q$.

Right whiskering uses an intermediate triangle. For $r:b\to c$, fill the
horn missing face $2$ with
\begin{equation}\label{eq:wr-horn}
 D_0=s_0r,\qquad D_1=\tau_{p,r},\qquad D_3=\eta^{-1}.
\end{equation}
Its missing face $U(\eta,r)$ belongs to $\Tri(q,p\st r,r)$. Put
\begin{equation}\label{eq:wr-def}
 \wr(\eta,r)=\cmp\bigl(U(\eta,r),\tau_{q,r}\bigr).
\end{equation}
The inverse in \eqref{eq:wr-horn} ensures that $\wr(\eta,r)$ is a cell $p\st r\Rightarrow q\st r$.

For composable $p,q,r$, let $V(p,q,r)$ be face $2$ of the filler with
\begin{equation}\label{eq:ass-horn}
 D_0=\tau_{q,r},\qquad D_1=\tau_{p\st q,r},\qquad D_3=\tau_{p,q}.
\end{equation}
It belongs to $\Tri(p,(p\st q)\st r,q\st r)$. Define
\begin{equation}\label{eq:ass-def}
 \ass(p,q,r)=\cmp\bigl(V(p,q,r),\tau_{p,q\st r}\bigr),
\end{equation}
a cell $(p\st q)\st r\Rightarrow p\st(q\st r)$. For $p:a\to b$ the
unit comparisons are
\[
 \lu(p)=\cmp(\tau_{e_a,p},s_0p)\colon e_a\st p\Rightarrow p,\qquad
 \ru(p)=\cmp(\tau_{p,e_b},s_1p)\colon p\st e_b\Rightarrow p.
\]
Every horn displayed here is compatible by the triangle boundaries and the
simplicial identities. For example, the three compatibilities of
\eqref{eq:wr-horn} reduce respectively to the common edge $r$, the identity
$e_b$, and the edge $p$. Appendix~\ref{app:boundaries} records the
faces and common edges of these basic horns.

\subsection{The two prescribed seed boundaries}\label{sub:seed-inputs}

For the first seed take an edge $p:a\to b$, parallel edges
$q,q':b\to c$, a cell $\eta:q\Rightarrow q'$ and an edge $r:c\to d$.
Put
\begin{align*}
 \mu&=\wr(\wl(p,\eta),r),\\
 \mu'&=\ass(p,q,r)\vcomp
   \bigl(\wl(p,\wr(\eta,r))\vcomp
                  \ass(p,q',r)^{-1}\bigr).
\end{align*}
These are parallel cells from $(p\st q)\st r$ to $(p\st q')\st r$.
The parentheses fix the order of vertical composition. The ordered
faces of the mixed-whiskering witness are
\begin{equation}\label{eq:seed-boundaries}
 \bd_1=(\varepsilon_d,\mu',\mu,\rho_{(p\st q)\st r}).
\end{equation}

For the second seed we construct two back triangles with the same
boundary. A further horn filling produces a loop $F$, which the seed
contracts. We specify the loop below.

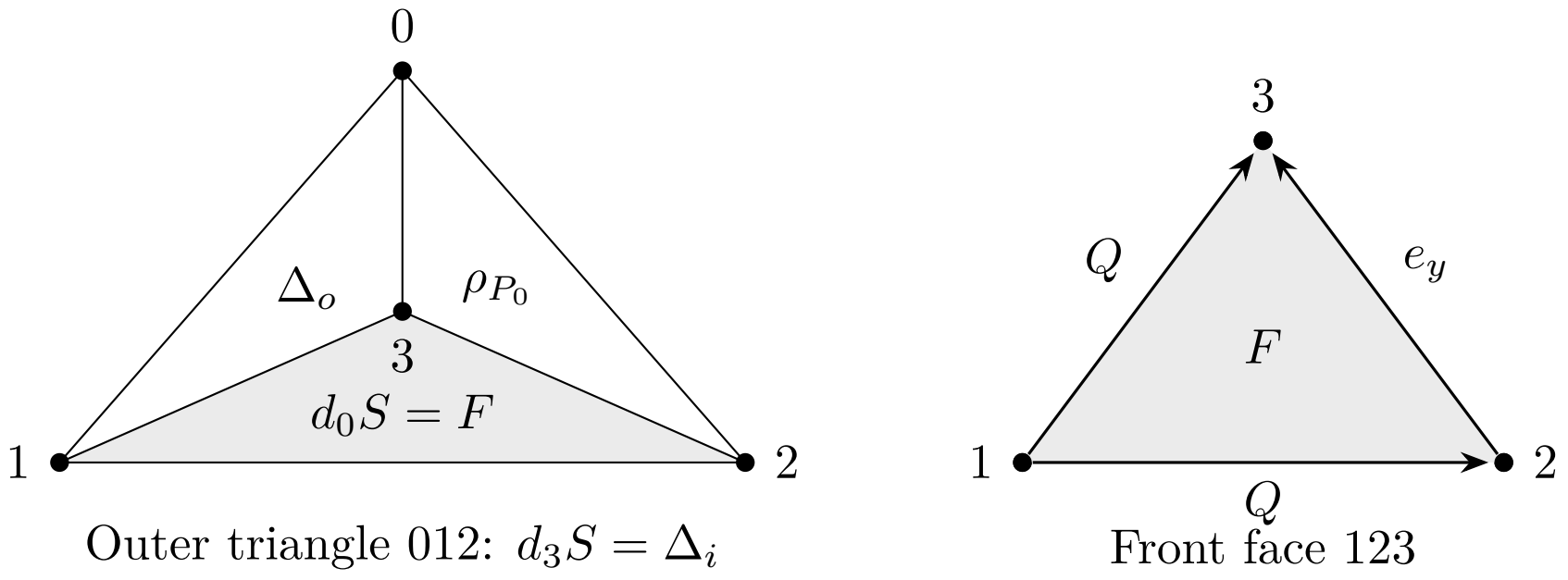
\begin{figure}[!htb]
\centering
\leavevmode
\AltBegin{Left: the tetrahedron S projected onto its face 012, with vertex 3 in the interior. Triangle 012 carries Delta-i, triangle 013 carries Delta-o, triangle 023 carries the degenerate cell rho of P0, and the shaded triangle 123 is the front face F. Right: the face 123 enlarged, with the edge Q from 1 to 2, the edge Q from 1 to 3, and the degenerate edge at y from 2 to 3.}%
\begin{tikzpicture}[font=\small, line join=round,
    vertex/.style={circle, fill=black, inner sep=1.35pt},
    face/.style={inner sep=1pt}]
  \coordinate (v0) at (0,2.8);
  \coordinate (v1) at (-2.45,0);
  \coordinate (v2) at (2.45,0);
  \coordinate (v3) at (0,1.08);
  \fill[black!8] (v1)--(v2)--(v3)--cycle;
  \draw (v0)--(v1)--(v2)--cycle (v0)--(v3)--(v1) (v3)--(v2);
  \foreach \v/\pos in {0/above,1/left,2/right,3/below}{
    \node[vertex,label={\pos:$\v$}] at (v\v) {};
  }
  \node[face] at (-.68,1.25) {$\Delta_o$};
  \node[face] at ( .68,1.25) {$\rho_{P_0}$};
  \node[face] at (0,.34) {$d_0S=F$};
  \node at (0,-.60) {Outer triangle $012$: $d_3S=\Delta_i$};
  \begin{scope}[xshift=6.15cm]
    \node[vertex,label=left:{$1$}] (f1) at (-1.72,0) {};
    \node[vertex,label=right:{$2$}] (f2) at (1.72,0) {};
    \node[vertex,label=above:{$3$}] (f3) at (0,2.30) {};
    \fill[black!8] (f1.center)--(f2.center)--(f3.center)--cycle;
    \tikzset{edge/.style={-{Stealth[length=2mm]},semithick,shorten >=1pt}}
    \draw[edge] (f1)--node[below] {$Q$} (f2);
    \draw[edge] (f1)--node[above left] {$Q$} (f3);
    \draw[edge] (f2)--node[above right] {$e_y$} (f3);
    \foreach \v in {1,2,3}{\node[vertex] at (f\v.center) {};}
    \node at (0,.83) {$F$};
    \node at (0,-.60) {Front face $123$};
  \end{scope}
\end{tikzpicture}%
\AltEnd
\caption{The front face $F=d_0S$ of the chosen tetrahedron $S$. Faces
$d_1S$, $d_2S$ and $d_3S$ carry $\rho_{P_0}$, $\Delta_o$ and
$\Delta_i$, respectively. The enlarged face $123$ has $Q$ on the edges
$12$ and $13$ and $e_y$ on $23$.}
\label{fig:front-face}
\end{figure}

Fix edges $a\xrightarrow{p}b\xrightarrow{q}c\xrightarrow{r}d
\xrightarrow{s}y$. Write $Q=q\st(r\st s)$,
$P_0=((p\st q)\st r)\st s$ and $P_4=p\st Q$.
Write $w(q,r,s)$ for the missing face $1$ of the chosen filler of the
$\Lambda^3_1$ horn with faces $0,2,3$ equal to $\tau_{r,s}$,
$\tau_{q,r\st s}$ and $\tau_{q,r}$, respectively. Each row of the
following table gives faces $0,1,3$ of a $\Lambda^3_2$ horn. The missing
face $2$ of its chosen filler is the back triangle in the first column.
\[
\begin{array}{c|ccc}
d_2 & d_0 & d_1 & d_3\\ \hline
\Delta_o & \tau_{q,r\st s} & V(p\st q,r,s) & \tau_{p,q}\\
\Delta_i & w(q,r,s) & U(\ass(p,q,r),s) & \tau_{p,q\st r}
\end{array}
\]
Both back triangles have ordered boundary $(Q,P_0,p)$. For example,
$w(q,r,s)$ has boundary $(s,Q,q\st r)$ and
$U(\ass(p,q,r),s)$ has boundary $(s,P_0,p\st(q\st r))$.
Fill the $\Lambda^3_0$ horn with faces $d_1=\rho_{P_0}$, $d_2=\Delta_o$,
$d_3=\Delta_i$, using the chosen filler. Call its tetrahedron $S$ and
put $F=d_0S$. The face identities give $\partial F=(e_y,Q,Q)$, where
$e_y=s_0y$, so $F$ is a cell $Q\Rightarrow Q$.
Figure~\ref{fig:front-face} shows how the front loop sits in $S$.

The second boundary is
\begin{equation}\label{eq:front-input}
 \bd_2=(\varepsilon_y,\rho_Q,F,\rho_Q).
\end{equation}
A filler gives exactly the contraction
\begin{equation}\label{eq:fs2}
 F\simeq_3 \rho_Q.
\end{equation}
Each of $w,V,U,\Delta_i,\Delta_o$ and $F$ is defined as a face of a
chosen filler, so the defining equations also show directly that a
strict map preserves each intermediate simplex.

For a direct pentagon witness we use the boundary
\begin{equation}\label{eq:pent-input}
 \bd_3=(\varepsilon_y,\pi_{\mathrm l},\pi_{\mathrm s},\rho_{P_0}),
\end{equation}
where \eqref{eq:pentagon-short} and \eqref{eq:pentagon-long} define
the two composites. Both run from $P_0$ to $P_4$. The front loop in
\eqref{eq:front-input} lives on $Q:b\to y$ before left whiskering by
$p$, whereas the pentagon ends at $P_4=p\st Q:a\to y$. The two
boundaries are related by Lemma~\ref{lem:front-conversion}.

\begin{proof}[Proof of Theorem~\ref{thm:natural-seeds}]
For mixed whiskering the shape is $\Delta^2/[1,2]$ with an incoming
interval at $0$ and an outgoing one at the collapsed vertex. Start at
the collapsed vertex, attach the edge $[0,1]$ by its target, then
attach $\Delta^2$ along $\Lambda^2_1$ with $[1,2]$ sent to the
degenerate edge. Attach the two intervals by their incident endpoints.
This gives exactly the data $p,\eta,r$ with $d_0\eta$ degenerate.
For the other two boundaries start at $a$ and attach $p,q,r,s$ in
order by their sources. The result is the four-edge spine of $\Delta^4$.
All these attachments are pushouts of horn inclusions, so both shapes
are weakly contractible.

The three lists of faces satisfy \eqref{eq:path3} on the universal
inputs. Thus Theorem~\ref{thm:principle} gives contractibility. To
obtain specific witnesses, use the presentations just given and cone
each successive horn filling in the recipes as in
Proposition~\ref{prop:cone}. Write $C_x z$ for the resulting cone on
a face $z$ of the universal recipe evaluated at $x$. On a degeneracy
$s_i z$ this means $s_{i+1}C_x z$. In the following display $\Phi^4_0$
takes the four known faces in order $1,2,3,4$.
\[
\begin{aligned}
 \omega_1&=d_0\Phi^4_0(C_x\varepsilon_d,C_x\mu',C_x\mu,
                                 C_x\rho_{(p\st q)\st r}),\\
 \omega_2&=d_0\Phi^4_0(C_x\varepsilon_y,C_x\rho_Q,C_x F,C_x\rho_Q),\\
 \omega_3&=d_0\Phi^4_0(C_x\varepsilon_y,C_x\pi_{\mathrm l},
                                C_x\pi_{\mathrm s},C_x\rho_{P_0}).
\end{aligned}
\]
Equation~\eqref{eq:cone-output} verifies the four faces in each case.
Every horn of the original recipes has dimension at most three, so
coning uses horns only through dimension four.
\end{proof}

\section{From simplices to path tracks}\label{sec:reflection}

The cells $\PathTwo$ and $\PathThree$ are the edges and certain triangles
of a mapping complex, and this lets us compare them with homotopies in
the realization. For vertices $a,b$ of a Kan complex $K$, the mapping
complex pinched at the target has
\begin{equation}\label{eq:pinched}
 M_K(a,b)_n=\{\sigma\in K_{n+1}:\sigma(0)=a,\ d_0\sigma=b^{(n)}\},
 \qquad d_i^M=d_{i+1},\quad s_i^M=s_{i+1},
\end{equation}
where $\sigma(0)$ is the initial vertex of $\sigma$ and $b^{(n)}$ is
the degenerate $n$-simplex at $b$. In other words $M_K(a,b)$ is the
fiber over $b$ of the projection $K_{a/}\to K$ from the coslice. It is
the left-pinched morphism space of \cite[Tag~01KY]{kerodon},
which is Kan by \cite[Tag~01L0]{kerodon}. Its vertices are the actual edges $a\to b$, and its edges $p\to q$
are the cells $\PathTwo_K(p,q)$. A tetrahedron with faces
\eqref{eq:path3} is exactly a triangle in $M_K(a,b)$ with faces
$(\theta,\eta,s_0^Mp)$. This realizes the equality criterion for
parallel edges in the fundamental groupoid of a Kan complex
\cite[Tags~003V, 0040 and~0049]{kerodon}. Indeed the indicated triangle
implies $[\eta]=[\theta]$ by the composition law. For the converse,
recall that two edges $\eta,\theta:p\to q$ of the Kan complex
$M=M_K(a,b)$ have the same class exactly when there is a triangle $h$
in $M$ with faces $(s_0^Mq,\theta,\eta)$. Such a triangle gives one
with faces $(\theta,\eta,s_0^Mp)$, namely face $2$ of a tetrahedron in
$M$ whose faces $0,1,3$ are $h$, $s_1^M\eta$ and $s_0^M\eta$. In
particular
\begin{equation}\label{eq:path3-class}
 \eta\simeq_3\theta\quad\Longleftrightarrow\quad
 [\eta]=[\theta]\text{ in }\Pi_1M_K(a,b).
\end{equation}

Work in compactly generated spaces, and for a space $X$ with points
$a,b$ write $\Pth_{a,b}X$ for the space of paths from $a$ to $b$. For
the singular complex there is an isomorphism
\begin{equation}\label{eq:sing-iso}
 M_{\Sing X}(a,b)\ \cong\ \Sing(\Pth_{a,b}X),\qquad
 \sigma\longmapsto\bigl((x,t)\mapsto\sigma(1-t,tx_0,\ldots,tx_n)\bigr),
\end{equation}
where $x=(x_0,\ldots,x_n)\in|\Delta^n|$ and $t\in I=[0,1]$. Indeed the
map $|\Delta^n|\times I\to|\Delta^{n+1}|$, $(x,t)\mapsto(1-t,tx)$, is
the quotient that collapses $|\Delta^n|\times\{0\}$ to the vertex $0$,
and it carries $|\Delta^n|\times\{1\}$ onto the face opposite to that
vertex. A map $|\Delta^{n+1}|\to X$ that sends the vertex $0$ to $a$
and the opposite face to $b$ is therefore the same as a map
$|\Delta^n|\times I\to X$ that is constant at $a$ for $t=0$ and at $b$
for $t=1$, and the correspondence is compatible with the operators in
\eqref{eq:pinched}.

Now let $K$ be a Kan complex. The unit $K\to\Sing|K|$ is a homotopy
equivalence of Kan complexes \cite[Tags~0142 and~00UB]{kerodon}, and
it induces a map $M_K(a,b)\to M_{\Sing|K|}(a,b)$. To see that this map
is a homotopy equivalence, compare both sides with the fibers at
$(a,b)$ of the Kan fibrations $\Fun(\Delta^1,L)\to L\times L$, for
$L=K$ and $L=\Sing|K|$ \cite[Tag~00TM]{kerodon}. The pinch map from
$M_L(a,b)$ to this fiber is a homotopy equivalence and is natural in
$L$ \cite[Tag~01L5]{kerodon}. Evaluation at $0$ is a homotopy
equivalence $\Fun(\Delta^1,L)\to L$ by contraction of $\Delta^1$, so
the unit induces weak equivalences on the total spaces and on the bases
of the two fibrations, hence on their fibers
\cite[Tag~00ZN]{kerodon}. Together with \eqref{eq:sing-iso} we obtain
\begin{equation}\label{eq:map-equiv}
 M_K(a,b)\ \xrightarrow{\sim}\ M_{\Sing|K|}(a,b)
 \ \cong\ \Sing(\Pth_{a,b}|K|).
\end{equation}

\begin{proposition}[Reflection with fixed faces]\label{prop:reflection}
The induced functor $J_{a,b}:\Pi_1M_K(a,b)\to\Pi_1\Pth_{a,b}|K|$ is an
equivalence. For fixed parallel edges $p,q$, every track $Jp\Rightarrow
Jq$ is represented by a simplex $\eta\in\PathTwo_K(p,q)$, and
$J\eta=J\theta$ if and only if $\eta\simeq_3\theta$.
\end{proposition}
\begin{proof}
Apply $\Pi_1$ to \eqref{eq:map-equiv}. Fullness gives representatives,
and faithfulness with \eqref{eq:path3-class} gives a single tetrahedron
with exactly the four prescribed faces. Explicitly, by
\eqref{eq:sing-iso}, $Jp(t)=|p|(1-t,t)$ and $J\eta$ is represented by
the homotopy
\begin{equation}\label{eq:cone-track}
 \hat\eta(\zeta,t)=|\eta|(1-t,t(1-\zeta),t\zeta),\qquad \zeta,t\in I,
\end{equation}
which runs from $Jp$ at $\zeta=0$ to $Jq$ at $\zeta=1$.
\end{proof}

\subsection{The path bigroupoid and its triangle tracks}\label{sec:geometric}
For a space $X$, the path bigroupoid $\BB(X)$ has points as objects,
paths as $1$-cells and tracks as $2$-cells \cite{hkk}. Its composition
is concatenation $\otimes$ in execution order. The associator
$\Asc_{f,g,h}$ changes $(f\otimes g)\otimes h$ to
$f\otimes(g\otimes h)$. Its left and right unitors $L_f,R_f$ delete the
constant initial or terminal interval. We write $e$ for a constant
path. For a vertex $b$ the path $Je_b$ is the constant path at $b$, and
in track formulas we also write it $e_b$. Throughout, $t$ is the
parameter along a path and $\zeta$ is the parameter of a homotopy.

A \emph{schedule} is a continuous nondecreasing map $I\to I$ fixing $0$
and $1$. It may be constant on subintervals. For a path $\gamma$ and a
path of schedules $(\varphi_\zeta)_{\zeta\in I}$, the map
$(\zeta,t)\mapsto\gamma(\varphi_\zeta(t))$ is a homotopy relative to the
endpoints from $\gamma\circ\varphi_0$ to $\gamma\circ\varphi_1$. The
tracks $\Asc$, $L$ and $R$, their tensor products with identity tracks
and their composites are represented in this way, with $\gamma$ the
concatenation of the paths involved, omitting the constant paths that
$L$ and $R$ insert or delete. These come from intervals on which the
schedule is constant. Schedules form a convex set. Hence two paths of
schedules with the same initial and final schedules, applied to the
same path $\gamma$, represent the same track, because linear
interpolation between them gives a homotopy relative to the boundary of
the square. Every appeal below to \emph{interpolation of schedules}, or
to convexity of schedules, uses exactly this statement. The leaf-action
step in the proof of Theorem~\ref{thm:unital-routes} also uses a
two-parameter version, described there.

For $\tau\in\Tri(p,m,q)$, define a track
$\trk_\tau:Jp\otimes Jq\Rightarrow Jm$ as follows. In the standard
triangle let
\[
 \out(t)=
 \begin{cases}
 (1-2t,2t,0),&0\leq t\leq\frac12,\\
 (0,2-2t,2t-1),&\frac12\leq t\leq1,
 \end{cases}
 \qquad \dia(t)=(1-t,0,t).
\]
The homotopy representing $\trk_\tau$ is
\begin{equation}\label{eq:triangle-track}
 \tilde\tau(\zeta,t)=|\tau|\bigl((1-\zeta)\out(t)+\zeta\dia(t)\bigr).
\end{equation}
It fixes endpoints. If $\tau=s_0p$, its track is $L_{Jp}$. If
$\tau=s_1p$, it is $R_{Jp}$. Indeed, the corresponding maps factor
through the standard edge, where the two reparametrizations are homotopic
relative to the boundary.

\begin{lemma}[Compatibility of cone and triangle tracks]\label{lem:normalization}
For $\eta\in\PathTwo_K(p,q)$, the cone interpretation
\eqref{eq:cone-track} satisfies
\begin{equation}\label{eq:unit-normalization}
 J\eta=R_{Jp}^{-1}\vcomp \trk_\eta.
\end{equation}
\end{lemma}
\begin{proof}
The edge $[1,2]$ of $|\eta|$ is constant, so the characteristic map of
$\eta$ factors through the quotient $|\Delta^2|/|[1,2]|$. The two
homotopies in \eqref{eq:unit-normalization} lift to squares in this
quotient with identical boundary. The initial and final paths are
$[0,1]$ and $[0,2]$, and both endpoint sides are constant. Since the
quotient is contractible, their boundary cylinder extends over a ball.
Composing the resulting relative homotopy with the map to $|K|$ proves
the formula.
\end{proof}

\begin{lemma}[Tetrahedron equation]\label{lem:tetrahedron}
Let $\sigma$ be a $3$-simplex of $K$ with edges $p_{ij}$ and triangle
tracks $\trk_{ijk}$, for $i<j<k$. In $\BB(|K|)$,
\begin{equation}\label{eq:tetrahedron}
 (\trk_{012}\otimes1)\vcomp \trk_{023}
 = \Asc_{Jp_{01},Jp_{12},Jp_{23}}\vcomp
          (1\otimes \trk_{123})\vcomp \trk_{013}.
\end{equation}
\end{lemma}
\begin{proof}
Both sides are tracks from
$(Jp_{01}\otimes Jp_{12})\otimes Jp_{23}$ to $Jp_{03}$.
Represent each triangle track by \eqref{eq:triangle-track} and the
associator by its standard edge-path reparametrization. The two resulting
square maps lift into $|\Delta^3|$ with the same boundary. Pointwise linear
interpolation in this convex simplex is a homotopy relative to the boundary.
Composing with $|\sigma|$ gives the asserted equality.
\end{proof}

For reference, write the two ambient unit identities used in the
calculations below as
\begin{align}
 \Asc_{f,g,e}\vcomp(1_f\otimes R_g)&=R_{f\otimes g},\label{eq:ambient-right}\\
 \Asc_{f,e,g}\vcomp(1_f\otimes L_g)&=R_f\otimes1_g.\label{eq:ambient-triangle}
\end{align}
Naturality also gives
$(h\otimes1_e)\vcomp R_v=R_u\vcomp h$ for a track $h:u\Rightarrow v$.
The first two follow by interpolation of schedules. For naturality,
apply the unitor schedules to each path of a representative of $h$.

\section{Tracks of the chosen operations}\label{sec:constructors}

We now compute the track of each operation of
Section~\ref{sec:recipes}. The formulas involve the filler function
only through the tracks of the chosen composition triangles
(Remark~\ref{rem:dependence}). Set
\begin{equation}\label{eq:c}
 c_{p,q}=\trk_{\tau_{p,q}}:Jp\otimes Jq\Longrightarrow J(p\st q).
\end{equation}

\begin{theorem}[Fixed-recipe transport formulas]\label{thm:constructors}
The operations of Section~\ref{sec:recipes} satisfy the following
identities, in which $p:a\to b$ in \eqref{eq:junit}, and the edges and
cells are as in the definitions of the operations.
\begin{align}
 J\rho_p&=1_{Jp},\label{eq:jrefl}\\
 J(\eta\vcomp\theta)&=J\eta\vcomp J\theta,
 &J(\eta^{-1})&=(J\eta)^{-1},\label{eq:jvertical}\\
 J\cmp(\tau_1,\tau_2)&=\trk_{\tau_1}^{-1}\vcomp \trk_{\tau_2},\label{eq:jcmp}\\
 J\wl(r,\eta)&=c_{r,p}^{-1}\vcomp(1\otimes J\eta)\vcomp c_{r,q},\label{eq:jwl}\\
 J\wr(\eta,r)&=c_{p,r}^{-1}\vcomp(J\eta\otimes1)\vcomp c_{q,r},\label{eq:jwr}\\
 J\ass(p,q,r)&=c_{p\st q,r}^{-1}\vcomp(c_{p,q}^{-1}\otimes1)
                   \vcomp \Asc_{Jp,Jq,Jr}\notag\\[-0.35em]
 &\hspace{2.4em}\vcomp(1\otimes c_{q,r})\vcomp c_{p,q\st r},\label{eq:jass}\\
 J\lu(p)&=c_{e_a,p}^{-1}\vcomp L_{Jp},
 &J\ru(p)&=c_{p,e_b}^{-1}\vcomp R_{Jp}.\label{eq:junit}
\end{align}
\end{theorem}
\begin{proof}
We apply Lemma~\ref{lem:tetrahedron} to the actual tetrahedra supplied
by the recipes and simplify with the unit identities.

\emph{Identity and vertical operations.}
Equation~\eqref{eq:jrefl} follows from
$\trk_{s_1p}=R_{Jp}$ and Lemma~\ref{lem:normalization}.
For vertical composition, write $\psi=\eta\vcomp\theta$ and apply
\eqref{eq:tetrahedron} to the tetrahedron with faces
$(\varepsilon_b,\theta,\psi,\eta)$. Since
$\trk_{\varepsilon_b}=R_{e_b}$, its equation is
\[
 (\trk_\eta\otimes1)\vcomp \trk_\theta
 =\Asc_{Jp,e_b,e_b}\vcomp(1\otimes R_{e_b})\vcomp \trk_\psi.
\]
Normalize the path triangles by \eqref{eq:unit-normalization}. Naturality
of $R$ changes the left side to
$R_{Jp\otimes e_b}\vcomp R_{Jp}\vcomp J\eta\vcomp J\theta$, and
equation~\eqref{eq:ambient-right} changes the right side to
$R_{Jp\otimes e_b}\vcomp R_{Jp}\vcomp J\psi$.
Cancelling the common invertible prefix proves the formula.
The tetrahedron with faces
$(\varepsilon_b,\eta^{-1},\rho_p,\eta)$ similarly gives
$J\eta\vcomp J(\eta^{-1})=1$, and the inverse formula follows in the
hom groupoid.

\emph{Triangle comparison.}
Let $p,q$ be the common outer edges and $m,n$ the middle edges of
$\tau_1,\tau_2$. Put $h=J\cmp(\tau_1,\tau_2)$.
The tetrahedron in \eqref{eq:comparison-horn} gives
\[
 (\trk_{\tau_1}\otimes1)\vcomp R_{Jm}\vcomp h
 =\Asc_{Jp,Jq,e}\vcomp(1\otimes R_{Jq})\vcomp \trk_{\tau_2}.
\]
Its left side is $R_{Jp\otimes Jq}\vcomp \trk_{\tau_1}\vcomp h$ by
naturality. Its right side is
$R_{Jp\otimes Jq}\vcomp \trk_{\tau_2}$ by
\eqref{eq:ambient-right}. Cancel the common unitor and then
$\trk_{\tau_1}$ to obtain \eqref{eq:jcmp}.

\emph{Left whiskering.}
The same calculation applied to \eqref{eq:wl-horn} gives
\[
 c_{r,p}\vcomp J\wl(r,\eta)
       =(1\otimes J\eta)\vcomp c_{r,q}.
\]
Here the normalization of its face $0$ is
$\trk_\eta=R_{Jp}\vcomp J\eta$. The unitor is removed by exactly the
same naturality and right-unit identity as in the comparison calculation.
Cancelling $c_{r,p}$ proves \eqref{eq:jwl}.

\emph{Right whiskering.}
Put $h=J\eta$ and $U=U(\eta,r)$. The tetrahedron
\eqref{eq:wr-horn} gives
\[
 \bigl((R_{Jq}\vcomp h^{-1})\otimes1\bigr)\vcomp c_{p,r}
 =\Asc_{Jq,e,Jr}\vcomp(1\otimes L_{Jr})\vcomp \trk_U.
\]
Equation~\eqref{eq:ambient-triangle} cancels the common factor
$R_{Jq}\otimes1$, leaving
$\trk_U=(h^{-1}\otimes1)\vcomp c_{p,r}$.
Now \eqref{eq:wr-def} and \eqref{eq:jcmp} give
\[
 J\wr(\eta,r)=\trk_U^{-1}\vcomp c_{q,r}
             =c_{p,r}^{-1}\vcomp(h\otimes1)\vcomp c_{q,r}.
\]
This also explains why the inverse in the intermediate horn does not
reverse the final whiskering.

\emph{Associator.}
For $V=V(p,q,r)$, equation~\eqref{eq:tetrahedron} reads
\[
 (c_{p,q}\otimes1)\vcomp c_{p\st q,r}
   =\Asc_{Jp,Jq,Jr}\vcomp(1\otimes c_{q,r})\vcomp \trk_V.
\]
Solve for $\trk_V$, invert, and compose with $c_{p,q\st r}$.
Equation~\eqref{eq:jcmp} and definition~\eqref{eq:ass-def} yield
\eqref{eq:jass}. Finally, \eqref{eq:junit} follows directly from
\eqref{eq:jcmp} and the tracks of the two degenerate triangles.
\end{proof}

\begin{corollary}[Horizontal transport and interchange]\label{cor:horizontal}
For $\eta:p\Rightarrow p'$ and $\theta:q\Rightarrow q'$, with $p,p'$
composable with $q,q'$, define
\[
 \eta\st\theta=\wr(\eta,q)\vcomp\wl(p',\theta).
\]
Then
\begin{equation}\label{eq:jhorizontal}
 J(\eta\st\theta)=c_{p,q}^{-1}\vcomp
             (J\eta\otimes J\theta)\vcomp c_{p',q'}.
\end{equation}
The alternative order
$\wl(p,\theta)\vcomp\wr(\eta,q')$ is related to
$\eta\st\theta$ by a $\PathThree$.
\end{corollary}
\begin{proof}
Substitute \eqref{eq:jwl} and \eqref{eq:jwr}. The adjacent comparison
and its inverse cancel. Functoriality of horizontal composition in the
path bigroupoid gives the displayed formula in both orders, and
Proposition~\ref{prop:reflection} then gives the $\PathThree$.
\end{proof}

\begin{remark}[Boundary locality]\label{rem:dependence}
The track $c_{p,q}$ depends on the selected composition triangle
$\tau_{p,q}$. For fixed inputs and composition triangles, the tetrahedron equation
gives the formulas of Theorem~\ref{thm:constructors} for any independent
choices of fillers for the constructor horns of Section~\ref{sec:recipes}.
Changing a $3$-horn filler can thus produce a different output simplex
with the same track. In the naturality theorems a strict map preserves
the filler function and hence every simplex in the boundary recipe.
For independently specified constructors,
preservation of those choices would have to be required of the maps.
\end{remark}

\section{Normal forms for structural and decorated routes}\label{sec:normalforms}

The structural cells of Section~\ref{sec:recipes} can be composed, and
arbitrary cells can act on individual edges. For any such composite we
prove the formula \eqref{eq:decorated}, which writes its track in terms
of its endpoints and its action on the leaves. The next two definitions
fix what a composite is.

\begin{definition}[Expressions and their evaluations]\label{def:expressions}
Fix $n\geq0$. The \emph{expressions of type $(i,j)$}, for
$0\leq i\leq j\leq n$, are generated as follows. The \emph{slot}
$\langle k\rangle$ is an expression of type $(k-1,k)$, for
$1\leq k\leq n$. The \emph{formal unit} $\one_i$ is an expression of
type $(i,i)$, for $0\leq i\leq n$. If $E_1$ has type $(i,j)$ and $E_2$
has type $(j,l)$, the pair $(E_1,E_2)$ is an expression of type
$(i,l)$. An \emph{expression on $n$ slots} is one of type $(0,n)$. It
contains every slot exactly once, in increasing order, and any number
of formal units.

A \emph{labelled word} of length $n$ in a chosen Kan complex $K$ is a
sequence $\mathbf p=(p_1,\ldots,p_n)$ of edges $p_k:a_{k-1}\to a_k$,
and for $n=0$ it is a single vertex $a_0$. For an expression $E$ of
type $(i,j)$ define an edge $\ev E(\mathbf p):a_i\to a_j$, a path
$B_E(\mathbf p)$ from $a_i$ to $a_j$ in $|K|$, and a track
$v_E(\mathbf p):B_E(\mathbf p)\Rightarrow J\ev E(\mathbf p)$ by
\begin{align*}
 \ev\langle k\rangle&=p_k, & \ev\one_i&=e_{a_i},
   & \ev(E_1,E_2)&=\ev E_1\st\ev E_2,\\
 B_{\langle k\rangle}&=Jp_k, & B_{\one_i}&=e_{a_i},
   & B_{(E_1,E_2)}&=B_{E_1}\otimes B_{E_2},\\
 v_{\langle k\rangle}&=1, & v_{\one_i}&=1,
   & v_{(E_1,E_2)}&=(v_{E_1}\otimes v_{E_2})\vcomp
                     c_{\ev E_1,\ev E_2}.
\end{align*}
Let $E$ be an expression on $n$ slots. Write $W(\mathbf p)$ for the
path that traverses $Jp_1,\ldots,Jp_n$ on $n$ intervals of equal
length, or the constant path at $a_0$ if $n=0$. Then
$B_E(\mathbf p)=W(\mathbf p)\circ\varphi_E$ for a piecewise linear
schedule $\varphi_E$ depending only on $E$. For $n>0$ it maps
each slot interval linearly onto its allotted interval of length $1/n$
and is constant on the intervals of formal units. For $n=0$ take
$\varphi_E=\id$. Let
$\rs_E(\mathbf p):W(\mathbf p)\Rightarrow B_E(\mathbf p)$ be the track
of the linear path of schedules from the identity to $\varphi_E$, or
the identity track if $n=0$, and put
\begin{equation}\label{eq:u}
 u_E(\mathbf p)=\rs_E(\mathbf p)\vcomp v_E(\mathbf p)\colon
 W(\mathbf p)\Longrightarrow J\ev E(\mathbf p).
\end{equation}
\end{definition}

A formal unit is a leaf of the expression and is not a slot. A slot
whose label $p_k$ happens to be a degenerate edge remains a slot, and
its path $Jp_k$ occupies an interval of $W(\mathbf p)$.

\begin{definition}[Structural steps, leaf actions and routes]\label{def:routes}
\emph{(i)} A \emph{structural step} $\pi:E\to E'$ between expressions
of the same type, together with its cell
$\pi(\mathbf p):\ev E(\mathbf p)\Rightarrow\ev E'(\mathbf p)$ for every
labelled word, is one of the following.
\begin{itemize}[leftmargin=2em,itemsep=0.1em]
\item An associator step $((E_1,E_2),E_3)\to(E_1,(E_2,E_3))$, with cell
 $\ass(\ev E_1,\ev E_2,\ev E_3)$.
\item A left unitor step $(\one_i,E)\to E$ for $E$ of type $(i,j)$,
 with cell $\lu(\ev E)$, or a right unitor step $(E,\one_j)\to E$,
 with cell $\ru(\ev E)$.
\item The reverse $E'\to E$ of one of these three steps, with the
 chosen inverse of its cell.
\item For a structural step $\pi:E\to E'$ with cell $z$ and an
 expression $G$, the step $(E,G)\to(E',G)$ with cell $\wr(z,\ev G)$,
 or the step $(G,E)\to(G,E')$ with cell $\wl(\ev G,z)$.
\end{itemize}
A unitor step thus inserts or deletes a formal unit. It is never
applied to a slot, whatever the label of that slot.

\emph{(ii)} Let $E$ be an expression on $n$ slots, let $\mathbf p$ and
$\mathbf q$ be labelled words with the same vertices, and let
$\boldsymbol\eta=(\eta_1,\ldots,\eta_n)$ with
$\eta_k\in\PathTwo_K(p_k,q_k)$. The \emph{leaf action}
$E[\boldsymbol\eta]:\ev E(\mathbf p)\Rightarrow\ev E(\mathbf q)$ is
defined by
\[
 \langle k\rangle[\boldsymbol\eta]=\eta_k,\qquad
 \one_i[\boldsymbol\eta]=\rho_{e_{a_i}},\qquad
 (E_1,E_2)[\boldsymbol\eta]
   =E_1[\boldsymbol\eta]\st E_2[\boldsymbol\eta],
\]
with the horizontal composite of Corollary~\ref{cor:horizontal}. Write
$H(\boldsymbol\eta):W(\mathbf p)\Rightarrow W(\mathbf q)$ for the track
that performs $J\eta_k$ on the $k$-th interval, or the identity track
if $n=0$.

\emph{(iii)} A \emph{route} $\pi$ from $(E,\mathbf p)$ to
$(E',\mathbf q)$, for expressions on $n$ slots, is a finite sequence of
structural steps and leaf actions, in any order, each starting at the
expression and labelled word where the previous one ended. A structural
step keeps the labelled word and a leaf action keeps the expression.
The cell of the route, also written $\pi$, is the vertical composite of
the cells of its members for a fixed bracketing, and it is
$\rho_{\ev E(\mathbf p)}$ for the empty sequence. Its \emph{leaf track}
$H_\pi:W(\mathbf p)\Rightarrow W(\mathbf q)$ is the composite of the
tracks $H(\boldsymbol\eta)$ of its leaf actions, in order. A route is
\emph{structural} if it contains no leaf action. Two routes have the
\emph{same labelled endpoints} if they have the same $(E,\mathbf p)$
and the same $(E',\mathbf q)$.
\end{definition}

The slots record occurrences, and a structural step moves brackets and
formal units only, so it does not change which label sits in which
slot. A cell on a composite edge is not a leaf action on its factors.

\begin{theorem}[Route normal form]\label{thm:unital-routes}
For every route $\pi$ from $(E,\mathbf p)$ to $(E',\mathbf q)$ in the
sense of Definition~\ref{def:routes}, including the case $n=0$,
\begin{equation}\label{eq:decorated}
 J\pi=u_E(\mathbf p)^{-1}\vcomp H_\pi\vcomp u_{E'}(\mathbf q).
\end{equation}
Two routes with the same labelled endpoints are related by a
$\PathThree$ exactly when their leaf tracks agree. In particular,
parallel structural routes always admit such a comparison.
\end{theorem}
\begin{proof}
\emph{Structural steps.} We first show, for every structural step
$\pi:E\to E'$ between expressions of any type, with cell $z$, that
\begin{equation}\label{eq:step-claim}
 v_E\vcomp Jz=\sigma_\pi\vcomp v_{E'}
\end{equation}
for a track $\sigma_\pi:B_E\Rightarrow B_{E'}$ that is one of $\Asc$,
$L$, $R$ or their inverses, tensored with identity tracks. For the
associator step, write $x_i=\ev E_i$, expand $v_E$ and use
\eqref{eq:jass}. The two composition comparisons of the source cancel,
and naturality of $\Asc$ gives
\[
 v_E\vcomp J\ass(x_1,x_2,x_3)
 =\bigl((v_{E_1}\otimes v_{E_2})\otimes v_{E_3}\bigr)\vcomp\Asc
   \vcomp(1\otimes c_{x_2,x_3})\vcomp c_{x_1,x_2\st x_3}
 =\Asc_{B_{E_1},B_{E_2},B_{E_3}}\vcomp v_{E'}.
\]
For the left unitor step, \eqref{eq:junit} and naturality of $L$ give
\[
 v_{(\one_i,E)}\vcomp J\lu(\ev E)
 =(1\otimes v_E)\vcomp L_{J\ev E}=L_{B_E}\vcomp v_E ,
\]
and the right unitor step is the same with $R$. For the reverse of a
step, invert \eqref{eq:step-claim} and use \eqref{eq:jvertical}. For a
step $(E,G)\to(E',G)$ with cell $\wr(z,\ev G)$, \eqref{eq:jwr} cancels
the comparison at the root and gives
\[
 v_{(E,G)}\vcomp J\wr(z,\ev G)
 =\bigl((v_E\vcomp Jz)\otimes v_G\bigr)\vcomp c_{\ev E',\ev G}
 =(\sigma_\pi\otimes1)\vcomp v_{(E',G)},
\]
by \eqref{eq:step-claim} for $\pi$, and the step $(G,E)\to(G,E')$ is
the same with \eqref{eq:jwl}. This proves \eqref{eq:step-claim} by
induction on the construction of the step.

Now let $E$ and $E'$ be expressions on $n$ slots. By
Section~\ref{sec:geometric} the track $\sigma_\pi$ is represented by a
path of schedules from $\varphi_E$ to $\varphi_{E'}$ applied to
$W(\mathbf p)$, where formal units correspond to constant intervals.
Convexity of schedules gives $\rs_E\vcomp\sigma_\pi=\rs_{E'}$, and
therefore
\[
 u_E(\mathbf p)\vcomp J\pi(\mathbf p)=u_{E'}(\mathbf p)
\]
for every structural step. For $n=0$ the paths $B_E$ are
constant and the schedule tracks and $\sigma_\pi$ are identities.
The paths $J\ev E$ can still be nonconstant.

\emph{Leaf actions.} Define a track
$B_E(\boldsymbol\eta):B_E(\mathbf p)\Rightarrow B_E(\mathbf q)$ by
$J\eta_k$ at the slot $\langle k\rangle$, the identity at a formal
unit, and the tensor product at a pair. Induction on $E$ using
\eqref{eq:jrefl} and \eqref{eq:jhorizontal} gives
\[
 v_E(\mathbf p)\vcomp J(E[\boldsymbol\eta])
 =B_E(\boldsymbol\eta)\vcomp v_E(\mathbf q).
\]
To identify $\rs_E(\mathbf p)\vcomp B_E(\boldsymbol\eta)$ with
$H(\boldsymbol\eta)\vcomp\rs_E(\mathbf q)$, choose homotopies
representing the tracks $J\eta_k$. For $\zeta,\zeta'\in I$ let
$\gamma_{\zeta,\zeta'}$ be the path that traverses the leaf paths at
stage $\zeta'$ of these homotopies, along the schedule
$(1-\zeta)\id+\zeta\varphi_E$. Every $\gamma_{\zeta,\zeta'}$ has the
same endpoints. The sides $\zeta'=0$, $\zeta=1$, $\zeta=0$ and
$\zeta'=1$ of the parameter square represent $\rs_E(\mathbf p)$,
$B_E(\boldsymbol\eta)$, $H(\boldsymbol\eta)$ and $\rs_E(\mathbf q)$, so
the two composites agree because the square is contractible. Hence
\[
 u_E(\mathbf p)\vcomp J(E[\boldsymbol\eta])
 =H(\boldsymbol\eta)\vcomp u_E(\mathbf q).
\]

\emph{Routes.} By \eqref{eq:jvertical} and \eqref{eq:jrefl} the track
of a route is the composite of the tracks of its members, for any
bracketing, and the identity for the empty route. Composing the two
step formulas cancels each intermediate $u$ against its inverse, which
proves \eqref{eq:decorated}. For two routes with the same labelled
endpoints, cancel the common endpoint comparisons and apply
Proposition~\ref{prop:reflection}. A structural route has leaf track
the identity.
\end{proof}

\begin{corollary}[Strictly natural structural witnesses]\label{cor:natural-coherence}
Let $\pi$ and $\pi'$ be structural routes from $E$ to $E'$, given as
sequences of structural steps, so that their cells are defined for
every labelled word in every chosen Kan complex. Then there are
tetrahedra
$\Xi(K,\mathbf p)\in\PathThree_K(\pi(\mathbf p),\pi'(\mathbf p))$
preserved by all strict maps. For a structural route $\pi:E\to E'$ and
leaf cells $\boldsymbol\eta$ from $\mathbf p$ to $\mathbf q$, the two
routes
$E[\boldsymbol\eta]\vcomp\pi(\mathbf q)$ and
$\pi(\mathbf p)\vcomp E'[\boldsymbol\eta]$ are likewise related by
tetrahedra preserved by all strict maps, as functions of
$(\mathbf p,\mathbf q,\boldsymbol\eta)$.
\end{corollary}
\begin{proof}
The input shape of a labelled word of length $n$ is the spine of
$\Delta^n$, or a vertex for $n=0$. For the second statement replace
each edge of the spine by the triangle with its edge $[1,2]$ collapsed,
as in the mixed-whiskering input. These pieces are contractible and
meet successively at vertices, so their union is contractible. In both
cases the two cells are built from the universal input by faces,
degeneracies and chosen fillers, and they have the same source and
target edges there. With the two degeneracies they form a uniform
boundary of the form \eqref{eq:path3} on a weakly contractible shape,
and Theorem~\ref{thm:principle} applies.
\end{proof}

Pointwise, without naturality, the corollary also follows from
Theorem~\ref{thm:unital-routes}, since in both cases the two routes
have the same leaf track. Independent leaf actions can change
the answer. Two freely specified parallel cells on one slot give two
pinched triangles glued along their common boundary. Their realization
is a sphere, and equality of their tracks imposes a condition on the
input (Example~\ref{ex:nonzero-unitor}).

\begin{figure}[!htb]
\centering
\leavevmode
\AltBegin{A pentagon of five bracketings of the product of p, q, r and s. Both paths run from the fully left-associated product to the fully right-associated product. The upper path has two associator arrows and first groups r with s. The lower path has three arrows: it rotates p, q, r, then p, the product of q and r, and s, then q, r, s.}%
\begin{tikzpicture}[font=\small,
    route arrow/.style={-{Stealth[length=2mm]},semithick},
    op/.style={font=\footnotesize,inner sep=2pt},
    expr/.style={inner xsep=3pt,inner ysep=3pt}]
  \node[expr] (start) at (-5.1,0) {$((p\st q)\st r)\st s$};
  \node[expr] (upper) at (0,1.45) {$(p\st q)\st(r\st s)$};
  \node[expr] (end) at (5.1,0) {$p\st(q\st(r\st s))$};
  \node[expr] (lowerL) at (-2.7,-1.55) {$(p\st(q\st r))\st s$};
  \node[expr] (lowerR) at (2.7,-1.55) {$p\st((q\st r)\st s)$};
  \draw[route arrow] (start)--node[op,above,sloped] {$\ass(p\st q,r,s)$} (upper);
  \draw[route arrow] (upper)--node[op,above,sloped] {$\ass(p,q,r\st s)$} (end);
  \draw[route arrow] (start)--node[op,right,xshift=3pt] {$\wr(\ass(p,q,r),s)$} (lowerL);
  \draw[route arrow] (lowerL)--node[op,below] {$\ass(p,q\st r,s)$} (lowerR);
  \draw[route arrow] (lowerR)--node[op,left,xshift=-3pt] {$\wl(p,\ass(q,r,s))$} (end);
\end{tikzpicture}%
\AltEnd
\caption{The short route $\pi_{\mathrm s}$ runs above and the long route
$\pi_{\mathrm l}$ below. Each arrow reassociates three consecutive factors.}
\label{fig:reassociation-pentagon}
\end{figure}
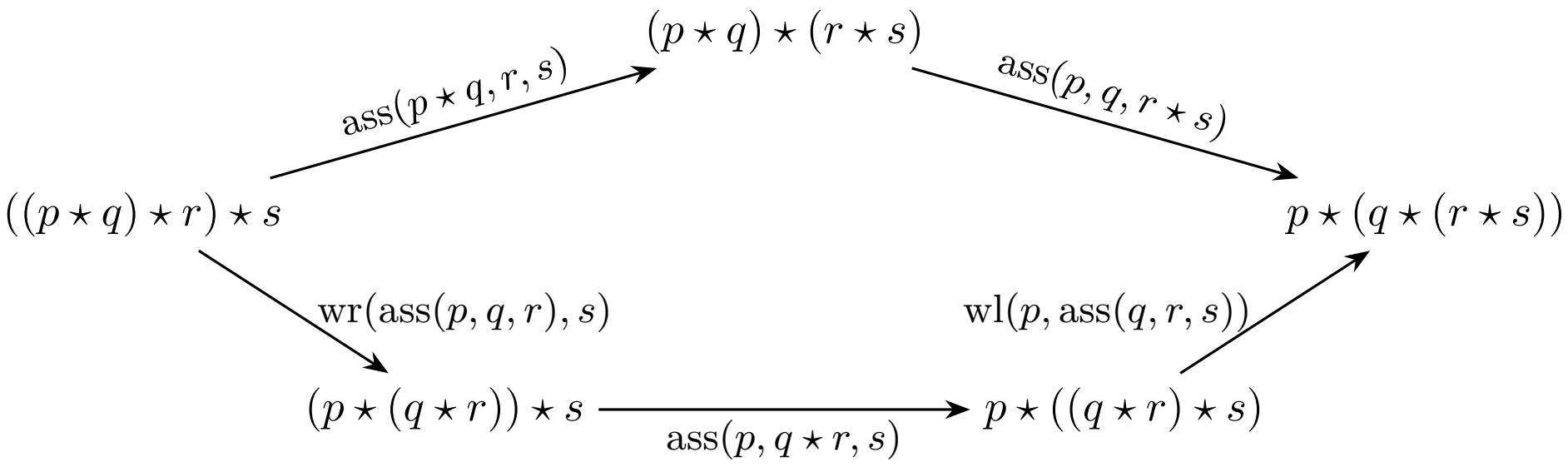

\paragraph{The pentagon.}
For four composable edges $p,q,r,s$, the short route is
\begin{equation}\label{eq:pentagon-short}
 \pi_{\mathrm s}=\ass(p\st q,r,s)\vcomp\ass(p,q,r\st s),
\end{equation}
and the long route is
\begin{equation}\label{eq:pentagon-long}
 \pi_{\mathrm l}=\bigl(\wr(\ass(p,q,r),s)\vcomp
                 \ass(p,q\st r,s)\bigr)\vcomp\wl(p,\ass(q,r,s)).
\end{equation}
Figure~\ref{fig:reassociation-pentagon} traces both routes from
$((p\st q)\st r)\st s$ to $p\st(q\st(r\st s))$.

Both are structural routes on four slots, from
$(((\langle1\rangle,\langle2\rangle),\langle3\rangle),\langle4\rangle)$
to
$(\langle1\rangle,(\langle2\rangle,(\langle3\rangle,\langle4\rangle)))$.
Formula~\eqref{eq:decorated} gives
$J\pi_{\mathrm s}=u_0^{-1}\vcomp u_4=J\pi_{\mathrm l}$, with $u_0,u_4$
the comparisons of the endpoint expressions, so the two routes are
related by a $\PathThree$.

\subsection{The bigroupoid determined by a filler function}\label{sub:quotient}

The Whitehead $2$-groupoid of Moerdijk and Svensson
\cite{moerdijk-svensson} is left adjoint to their nerve. As described
in \cite[Section~5, p.~10 of the preprint]{noohi}, its $1$-arrows
are homotopy classes of paths in the realization of the $1$-skeleton,
with homotopies taken there.
Hardie, Kamps and Kieboom construct the path bigroupoid of a space
\cite{hkk}, and Duskin treats nerves of bicategories \cite{duskin}. Here
the objects and $1$-cells are the vertices and \emph{actual edges} of
$K$, and the horizontal composite uses precisely its given filler
function.

\begin{theorem}[The fixed-filler fundamental bigroupoid]\label{thm:fixed-bigroupoid}
Let $K$ be a chosen Kan complex with filler function $\Phi$. The
following data define a bigroupoid $\mathcal G_\Phi(K)$. Its objects
are the vertices of $K$, and its hom groupoid from $a$ to $b$ is
$\Pi_1M_K(a,b)$, so that its $1$-cells are the edges of $K$ and its
$2$-cells $p\Rightarrow q$ are the classes of
$\PathTwo_K(p,q)$ under $\simeq_3$. The identity $1$-cell at $a$ is
$e_a$. Horizontal composition is $p\st q$ on $1$-cells and
$[\eta]\st[\theta]=[\eta\st\theta]$ on $2$-cells. The associator and
the unitors are the classes of $\ass(p,q,r)$, $\lu(p)$ and $\ru(p)$.
The functors $J_{a,b}$, with the tracks $c_{p,q}$ as composition
constraints and identity unit constraints, form a biequivalence
$\mathcal G_\Phi(K)\to\BB(|K|)$.
\end{theorem}
\begin{proof}
By Proposition~\ref{prop:reflection} each $J_{a,b}$ is faithful, so an
equation between classes of cells holds as soon as it holds for their
tracks. Formula \eqref{eq:jhorizontal} shows that $[\eta\st\theta]$
depends only on $[\eta]$ and $[\theta]$, and with \eqref{eq:jvertical}
and \eqref{eq:jrefl} that horizontal composition is a functor on the
product of hom groupoids. The naturality squares for the associator
and the unitors compare two routes with the same labelled endpoints and
the same leaf track, where the unit object in a unitor is a formal
unit. The pentagon and the triangle compare parallel structural routes.
Theorem~\ref{thm:unital-routes} gives equality of classes in each case.
For the pseudofunctor, naturality of the constraints is
\eqref{eq:jhorizontal}, and the associativity and unit axioms are
\eqref{eq:jass} and \eqref{eq:junit}. It is locally an equivalence by
Proposition~\ref{prop:reflection}. Each point of $|K|$ is joined by a
path to a vertex of a simplex containing it, which gives essential
surjectivity on objects. Finally, every $1$-cell is an equivalence: the
reverse of $Jp$ is isomorphic to the image of an edge $p'$ by local
essential surjectivity, and local fullness lifts the tracks from
$J(p\st p')$ and $J(p'\st p)$ to constant paths to $2$-cells of
$\mathcal G_\Phi(K)$.
\end{proof}

\paragraph{Changing the chosen fillers.}\label{sec:gauge}
The hom groupoids of $\mathcal G_\Phi(K)$ do not depend on $\Phi$. Let
$\Phi$ and $\Psi$ be two filler functions on the same simplicial set
$K$, and mark the operations and tracks built from each by a
superscript. For composable edges put
\[
 \chi^{\Phi,\Psi}_{p,q}=\cmp(\tau^\Phi_{p,q},\tau^\Psi_{p,q})
 \colon p\st_\Phi q\Longrightarrow p\st_\Psi q ,
\]
and for an expression $E$ of type $(i,j)$ and a labelled word define
$\chi^{\Phi,\Psi}_E:\ev^\Phi E\Rightarrow\ev^\Psi E$ by
\[
 \chi^{\Phi,\Psi}_{\langle k\rangle}=\rho_{p_k},\qquad
 \chi^{\Phi,\Psi}_{\one_i}=\rho_{e_{a_i}},\qquad
 \chi^{\Phi,\Psi}_{(E_1,E_2)}
  =\bigl(\chi^{\Phi,\Psi}_{E_1}\st_\Phi\chi^{\Phi,\Psi}_{E_2}\bigr)
   \vcomp\chi^{\Phi,\Psi}_{\ev^\Psi E_1,\ev^\Psi E_2}.
\]
The comparison, whiskering and vertical composition in these recipes
use $\Phi$. Only the choices of $3$-horn fillers can be varied
freely here while retaining the indicated classes
(Remark~\ref{rem:dependence}). Changing the composition triangles
can even change the endpoint edges.

\begin{proposition}[Change of filler function]\label{prop:gauge}
With these notations the following hold.
\begin{enumerate}[label=\textup{(\roman*)},leftmargin=2.4em,itemsep=0.1em]
\item $J\chi^{\Phi,\Psi}_{p,q}=(c^\Phi_{p,q})^{-1}\vcomp c^\Psi_{p,q}$,
 and
 $J\chi^{\Phi,\Psi}_E=(v^\Phi_E)^{-1}\vcomp v^\Psi_E$. For an
 expression on $n$ slots the latter equals
 $(u^\Phi_E)^{-1}\vcomp u^\Psi_E$.
\item The identity on objects and on hom groupoids, with composition
 constraints $[\chi^{\Psi,\Phi}_{p,q}]:p\st_\Psi q\Rightarrow
 p\st_\Phi q$ and identity unit constraints, is a biequivalence
 $\mathcal G_\Phi(K)\to\mathcal G_\Psi(K)$.
\item For a third filler function $\Omega$ and every expression $E$,
 $\chi^{\Phi,\Psi}_E\vcomp\chi^{\Psi,\Omega}_E\simeq_3
 \chi^{\Phi,\Omega}_E$.
\item For a route $\pi$ from $(E,\mathbf p)$ to $(E',\mathbf q)$,
 evaluated with $\Phi$ and with $\Psi$,
 $\pi^\Phi\vcomp\chi^{\Phi,\Psi}_{E'}(\mathbf q)\simeq_3
 \chi^{\Phi,\Psi}_E(\mathbf p)\vcomp\pi^\Psi$.
\end{enumerate}
\end{proposition}
\begin{proof}
(i) The first formula is \eqref{eq:jcmp}. The second holds at slots and
formal units by \eqref{eq:jrefl}. For a pair, write $x_m=\ev^\Phi E_m$
and $y_m=\ev^\Psi E_m$. By \eqref{eq:jhorizontal}, the first formula
and induction,
\[
 J\chi^{\Phi,\Psi}_{(E_1,E_2)}
 =(c^\Phi_{x_1,x_2})^{-1}\vcomp
  \bigl(J\chi^{\Phi,\Psi}_{E_1}\otimes J\chi^{\Phi,\Psi}_{E_2}\bigr)
  \vcomp c^\Psi_{y_1,y_2}
 =(v^\Phi_{(E_1,E_2)})^{-1}\vcomp v^\Psi_{(E_1,E_2)} .
\]
The track $\rs_E$ does not involve the fillers, which gives the last
statement.

(ii) The pseudofunctor constraint goes from the composite of the
images to the image of the composite, hence the reversed indices. Its
naturality follows by substituting (i) into \eqref{eq:jhorizontal}. For
the associativity axiom, substitute (i) and \eqref{eq:jass} for $\Phi$
and for $\Psi$. Both sides become
\[
 (c^\Psi_{p\st_\Psi q,r})^{-1}\vcomp
 \bigl((c^\Psi_{p,q})^{-1}\otimes1\bigr)\vcomp\Asc\vcomp
 (1\otimes c^\Phi_{q,r})\vcomp c^\Phi_{p,q\st_\Phi r}.
\]
The unit axioms follow in the same way from \eqref{eq:junit}. The
functor is the identity on objects and locally, so it is a
biequivalence.

(iii) and (iv). By (i) the two sides of (iii) have tracks
$(v^\Phi_E)^{-1}\vcomp v^\Psi_E\vcomp(v^\Psi_E)^{-1}\vcomp v^\Omega_E$
and $(v^\Phi_E)^{-1}\vcomp v^\Omega_E$. By (i) and
\eqref{eq:decorated}, both sides of (iv) have track
$(u^\Phi_E)^{-1}\vcomp H_\pi\vcomp u^\Psi_{E'}$, since the leaf track
does not involve the fillers. Apply
Proposition~\ref{prop:reflection}.
\end{proof}

The tetrahedra that witness
Proposition~\ref{prop:gauge}\,\textup{(iii)} can be chosen naturally
for maps that preserve all the filler functions involved. This uses
Theorem~\ref{thm:principle} for a family other than the horn
inclusions.

\begin{corollary}[Natural witnesses for several filler functions]\label{cor:gauge-natural}
Consider simplicial sets with three filler functions
$\Phi^1,\Phi^2,\Phi^3$, and the maps that are strict for all three.
For every expression $E$ on $n$ slots there are tetrahedra in
\[
 \PathThree_K\bigl(\chi^{1,2}_E(\mathbf p)\vcomp\chi^{2,3}_E(\mathbf p),
 \ \chi^{1,3}_E(\mathbf p)\bigr),
\]
defined for all such $K$ and all labelled words $\mathbf p$ of length
$n$ and preserved by these maps. Here
$\chi^{l,l'}_E=\chi^{\Phi^l,\Phi^{l'}}_E$, and the vertical composite
of the two cells is formed with $\Phi^1$. The simplicial set of such
natural choices is a contractible Kan complex.
\end{corollary}
\begin{proof}
These objects and maps are the algebras and strict maps of family (b)
of Example~\ref{ex:families} with $\mathcal L=\{1,2,3\}$, which is of
Kan type, so Proposition~\ref{prop:free} and
Theorem~\ref{thm:principle} apply. The input shape is the spine of
$\Delta^n$, or a vertex, and it is weakly contractible. On the
universal input the two cells are built from faces, degeneracies and
chosen fillers of the three functions, and they are parallel cells
from $\ev^1E$ to $\ev^3E$. With the two degeneracies they form a
uniform boundary of the form \eqref{eq:path3}, and
Theorem~\ref{thm:principle} gives the statement.
\end{proof}

\subsection{An associator with nonzero value}\label{sub:group-example}
Let $G$ be a group and $C$ an abelian group. Write $NG$ for the nerve
of $G$ and $\EM(C,2)$ for the Eilenberg--MacLane complex whose
$m$-simplices are the normalized $C$-valued $2$-cocycles on $\Delta^m$
\cite[Tags~00QT, 00QX, 00MG and~00W2]{kerodon}, and take the Kan
complex $NG\times\EM(C,2)$. Triangles of the second factor have labels
in $C$, and four labels $z_0,z_1,z_2,z_3$ in face order bound a
tetrahedron in this factor exactly when $z_0-z_1+z_2-z_3=0$. Use
multiplication in $G$ in execution order. A comparison between edges
$g,h$ requires $g=h$ in the nerve. For $g=h$, comparison labels add
vertically by the tetrahedron with labels $(0,z_1,z_2,z_3)$, and labels
$(0,z_1,z_2,0)$ give a $\PathThree$ precisely when $z_1=z_2$.

Choose the composition triangle over $(g,h)$ to have label $\nu(g,h)$
for an arbitrary function $\nu:G^2\to C$. These are independent inner
$2$-horns, and their choices extend to a filler function.
The tetrahedron defining $V(g,h,k)$ in \eqref{eq:ass-horn} gives
it label $\nu(g,h)+\nu(gh,k)-\nu(h,k)$. Comparing it with $\tau_{g,hk}$
subtracts this label from $\nu(g,hk)$. Thus the actual chosen associator
has label
\[
 (\cob\nu)(g,h,k)=\nu(h,k)-\nu(gh,k)+\nu(g,hk)-\nu(g,h),
\]
the group coboundary of $\nu$ for the trivial action of $G$ on $C$.
For a comparison cell of label $z$, the left whiskering horn gives
$z-z'+\nu(g,h)-\nu(g,h)=0$ for the new label $z'$. The intermediate
right triangle has label $\nu(g,h)-z$, since inversion negates $z$, and
comparison with the composition triangle gives $z$ again. The pentagon
is consequently the identity $\cob(\cob\nu)=0$. For example, with
$G=C=\mathbb Z$ written additively and $\nu(g,h)=gh^2$ we get
$(\cob\nu)(g,h,k)=2ghk$. The selected associator at $(1,1,1)$, a
triple of nonidentity edges, has label $2$, even though both bracketings
have underlying edge $3$. Competing structural routes between the same
expressions still agree.

\section{Comparisons with fixed source and target edges}\label{sec:pi2}

This section classifies the cells between two fixed parallel edges up to
$\simeq_3$, and determines which class a uniform recipe with a single
vertex as input can produce.

For an edge $p:a\to b$ of a Kan complex $K$, write $\Aut(Jp)$ for the
group of tracks $Jp\Rightarrow Jp$, that is,
$\pi_1(\Pth_{a,b}|K|,Jp)$ with composition in execution order. Let
$\overline{Jp}$ be the reverse path. The map
$\gamma\mapsto\gamma\otimes\overline{Jp}$ is a homotopy equivalence
$\Pth_{a,b}|K|\to\Omega_a|K|$ with homotopy inverse
$\lambda\mapsto\lambda\otimes Jp$, and it sends $Jp$ to the loop
$Jp\otimes\overline{Jp}$. A contraction of this backtracking loop is a
path in $\Omega_a|K|$ to the constant loop. Together these give
isomorphisms
\begin{equation}\label{eq:aut-pi2}
 \Aut(Jp)\ \cong\ \pi_1\bigl(\Omega_a|K|,Jp\otimes\overline{Jp}\bigr)
 \ \cong\ \pi_1\bigl(\Omega_a|K|,\mathrm{const}_a\bigr)=\pi_2(|K|,a).
\end{equation}
Two paths between the same points of $\Omega_a|K|$ induce isomorphisms
of fundamental groups that differ by an inner automorphism of the
target. The target is abelian, so \eqref{eq:aut-pi2} does not depend on
the contraction. We use it to regard $\Aut(Jp)$ as $\pi_2(|K|,a)$,
written additively.

\begin{theorem}[Comparison torsors]\label{thm:pi2}
Let $p,q:a\to b$ be parallel edges of a Kan complex $K$. The set
$\PathTwo_K(p,q)/{\simeq_3}$ is nonempty precisely when $Jp$ and $Jq$
are homotopic relative to endpoints. Suppose that it is nonempty.
\begin{enumerate}[label=\textup{(\roman*)},leftmargin=2.4em,itemsep=0.1em]
\item For $h\in\pi_2(|K|,a)$ and a cell $\theta:p\Rightarrow q$ there is
 a cell $h\cdot\theta:p\Rightarrow q$, unique up to $\simeq_3$, with
 $J(h\cdot\theta)=h\vcomp J\theta$, where $h$ is regarded as an element
 of $\Aut(Jp)$ by \eqref{eq:aut-pi2}. This defines a free and
 transitive action of $\pi_2(|K|,a)$ on $\PathTwo_K(p,q)/{\simeq_3}$.
\item For cells $\eta,\theta:p\Rightarrow q$ put
 \[
  \delta(\eta,\theta)=J\eta\vcomp(J\theta)^{-1}\in\Aut(Jp)
  \cong\pi_2(|K|,a).
 \]
 Then $\delta(\eta,\theta)=0$ exactly when $\eta\simeq_3\theta$, and
 for all cells $\eta_0,\eta_1,\theta$ and all $h$,
 \[
  \delta(\eta_0,h\cdot\theta)=\delta(\eta_0,\theta)-h,\qquad
  \delta(\eta_1,\theta)=\delta(\eta_1,\eta_0)+\delta(\eta_0,\theta).
 \]
\end{enumerate}
For a reference cell $\eta_0$, the map
$[\theta]\mapsto\delta(\eta_0,\theta)$ is thus a bijection from the set
of classes to $\pi_2(|K|,a)$. It takes the action in \textup{(i)} to
subtraction, and changing the reference cell to $\eta_1$ translates it
by $\delta(\eta_1,\eta_0)$.
\end{theorem}
\begin{proof}
By Proposition~\ref{prop:reflection}, $J$ identifies
$\PathTwo_K(p,q)/{\simeq_3}$ with the set of arrows from $Jp$ to $Jq$
in the groupoid $\Pi_1\Pth_{a,b}|K|$. This set is nonempty exactly when
the two paths lie in the same path component of $\Pth_{a,b}|K|$, that
is, when they are homotopic relative to endpoints. In a groupoid the
automorphism group of an object acts freely and transitively by
precomposition on the arrows from that object to another one in its
component, which gives (i) with \eqref{eq:aut-pi2}. In (ii), the first
statement is the faithfulness in Proposition~\ref{prop:reflection}. For
the formulas we compute in $\Aut(Jp)$:
\begin{align*}
 J\eta_0\vcomp(h\vcomp J\theta)^{-1}
   &=\bigl(J\eta_0\vcomp(J\theta)^{-1}\bigr)\vcomp h^{-1},\\
 J\eta_1\vcomp(J\theta)^{-1}
   &=\bigl(J\eta_1\vcomp(J\eta_0)^{-1}\bigr)\vcomp
     \bigl(J\eta_0\vcomp(J\theta)^{-1}\bigr).
\end{align*}
In additive notation for the abelian group $\Aut(Jp)$ these are the
two displayed identities. Translation by a fixed
class is bijective, so these formulas also give the asserted coordinates.
\end{proof}

\begin{proposition}[The class determined by a vertex input]\label{prop:point-origin}
Take the family of horn inclusions and the input shape $\Delta^0$, and
let $g$ be the generating vertex of $\UU\FF\Delta^0$. Let $p$ and $q$ be
edges of $\UU\FF\Delta^0$ from $g$ to $g$. For a chosen Kan complex $K$
and a vertex $a$ of $K$, write $\bar a\colon\FF\Delta^0\to K$ for the
strict map with $\bar a(g)=a$, and $p(K,a)=\bar a(p)$,
$q(K,a)=\bar a(q)$. Then the set
$\PathTwo_K(p(K,a),q(K,a))/{\simeq_3}$ has a distinguished element
$\mathsf c(K,a)$, and $f(\mathsf c(K,a))=\mathsf c(K',f(a))$ for every
strict map $f\colon K\to K'$. For every $2$-simplex $\eta$ of
$\UU\FF\Delta^0$ in $\PathTwo(p,q)$, the cell $\bar a(\eta)$ represents
$\mathsf c(K,a)$.
\end{proposition}
\begin{proof}
By Proposition~\ref{prop:free} the Kan complex $\UU\FF\Delta^0$ is
weakly contractible. The paths $Jp$ and $Jq$ are therefore homotopic
relative to endpoints and $\pi_2$ vanishes, so by
Theorem~\ref{thm:pi2} the set $\PathTwo(p,q)/{\simeq_3}$ in
$\UU\FF\Delta^0$ has exactly one element. A simplicial map sends a
simplex with faces \eqref{eq:path2} or \eqref{eq:path3} to a simplex
with the image faces. Hence $\bar a$ induces a map from this one-element
set to $\PathTwo_K(p(K,a),q(K,a))/{\simeq_3}$, and we let
$\mathsf c(K,a)$ be the image. Naturality holds because
$f\circ\bar a=\overline{f(a)}$ for a strict map $f$, and the last
statement holds by construction.
\end{proof}

The statement refers to all chosen Kan complexes with a vertex,
including those with several vertices. The proof evaluates on
$\FF\Delta^0$ itself, which has infinitely many vertices, because the
chosen filler of a horn $\Lambda^1_k\to X_r$ in the construction of
Proposition~\ref{prop:free} is an edge to a new vertex.

\subsection{A spherical unitor and higher witnesses}\label{sec:example}

We illustrate Theorem~\ref{thm:pi2}, and the scope of the
contractibility statement in Theorem~\ref{thm:principle}, in complexes
with a single vertex. For a based space $(X,*)$ let
$\Sings X\subseteq\Sing X$ consist of the singular simplices that send
all vertices to the basepoint. Every horn of dimension at least two
contains all vertices of its simplex, and a constant edge fills a
one-dimensional horn, so $\Sings X$ is a Kan complex with one vertex.
In \eqref{eq:pinched} the initial vertex and the opposite face of a
simplex of $M_{\Sing X}(*,*)$ lie at the basepoint, so
$M_{\Sings X}(*,*)=M_{\Sing X}(*,*)$, and by \eqref{eq:sing-iso} this
is $\Sing\Omega_*X$. Moreover
\begin{equation}\label{eq:sings-groups}
 \pi_j(|\Sings X|,*)\cong\pi_j(X,*)\qquad\text{for }j\geq1 .
\end{equation}
Indeed, the homotopy groups of a Kan complex at a vertex $v$ can be
computed from the simplices whose faces are all degenerate at $v$,
modulo homotopies that are again simplices with all vertices at $v$
\cite[Section~I.7]{goerss-jardine}. These simplices are the
same in $\Sings X$ and in $\Sing X$. For $\Sing X$, maps from
$\Delta^j/\partial\Delta^j$ and their based homotopies correspond by
adjunction to based sphere maps into $X$ and their based homotopies.
Applying this also to $|\Sings X|$ and using the weak equivalence
$\Sings X\to\Sing|\Sings X|$ \cite[Proposition~I.11.1]{goerss-jardine}
gives \eqref{eq:sings-groups}. By Theorem~\ref{thm:pi2},
the comparison classes between two parallel edges of $\Sings X$ that
are homotopic relative to endpoints form a torsor under $\pi_2(X,*)$.
This group is $\mathbb Z$, $0$ and $0$ for $X=S^2$, $S^1$ and $S^3$.

\begin{example}[The sign of a chosen unitor]\label{ex:nonzero-unitor}
In $\Sings S^2$ let $e$ be the degenerate edge, and choose as the
filler $\tau_{e,e}$ the degree-one quotient triangle
$\sigma:|\Delta^2|\to|\Delta^2|/\partial|\Delta^2|\cong S^2$. The other
fillers are arbitrary. Then $e\st e=e$. The tetrahedron that defines
$\lu(e)=\cmp(\sigma,s_0e)$ has faces
$(\rho_e,\lu(e),s_0e,\sigma)$ by \eqref{eq:comparison-horn}. Its
boundary in normalized singular chains is $-\lu(e)-\sigma$, so
$[\lu(e)]=-[\sigma]$ in $H_2(S^2)$, and $[\sigma]$ is a generator.
Since $s_0e=s_1e$, the right unit comparison $\ru(e)$ comes from the
same horn. A tetrahedron in $\PathThree(\lu(e),\rho_e)$ would have
normalized boundary $\lu(e)$ and would make this homology class
vanish. Hence $\lu(e)$ and $\rho_e$ are parallel cells $e\Rightarrow e$
that are not related by a $\PathThree$.

The equality $e\st e=e$ holds for this choice of filler and fails for
others. In $\Sings[0,1]$ based at $0$, choose for $\tau_{e,e}$ the
triangle $(x_0,x_1,x_2)\mapsto x_0x_2$ in barycentric coordinates. Its
edges $[0,1]$ and $[1,2]$ are constant and its edge $[0,2]$ is the
nonconstant loop $x_0\mapsto x_0(1-x_0)$. Thus $e\st e\neq e$ on the
universal input $\iota_{\Delta^0}$, and $\lu(e)$ and $\rho_e$ are not
parallel there. They are not a pair of recipes to which
Proposition~\ref{prop:point-origin} applies.
\end{example}

The contractibility in Theorem~\ref{thm:principle} concerns natural
families. Individual witnesses in one complex can be inequivalent even
for a constant boundary. In $\Sings S^3$ the constant tetrahedron and a
degree-one quotient $|\Delta^3|\to|\Delta^3|/\partial|\Delta^3|\cong S^3$
fill the same constant boundary, and a homotopy between them relative
to the boundary would identify based maps of degrees zero and one.

\section{What the motivating \texorpdfstring{$\lambda$}{lambda}-models can distinguish}\label{sec:models}

A surjection onto all
vertex endofunctions constrains the number of vertices. A truncation
condition on the ambient morphism spaces constrains the homotopy type
of each component of the core. We use the numbering of
\href{https://arxiv.org/abs/2604.12981v1}{arXiv:2604.12981v1}
for \cite{recursive} and of the third arXiv versions for
\cite{kinfty,domain-equations}. We reserve $K_0$ for the vertex set
and write $\Kst_n,\Kst_\infty$ for the stages and limit in \cite{kinfty}.

\subsection{Set-level reflexivity and the earlier soundness theorem}\label{sub:set-level}

Write $\mathsf F:K_0\to[K\to K]$ and $\mathsf G:[K\to K]\to K_0$ for the
application and abstraction maps of \cite[Definition~2.3, p.~4]{recursive},
written $F$ and $G$ there. That definition describes $[K\to K]$ as the
endofunction space on $0$-simplices used by the semantic
interpretation. We call the assumption that this means \emph{all}
functions $K_0\to K_0$ the \emph{full-function reading}. We impose it
only in this subsection. Section~\ref{sub:term-model} treats admissible
functions. The relation $\mathrm{TheoryEq}_K$ is equality of term denotations at every
valuation.

\begin{proposition}[Collapse of the equality theory]\label{prop:collapse}
Read \cite[Definitions~2.3 and~2.4, p.~4]{recursive} with $[K\to K]$ the set
of all functions $K_0\to K_0$. Then the reflexivity law
$\mathsf F(\mathsf G(f))=f$, called the $\eta$-law in
\cite[Definition~2.3, p.~4]{recursive}, forces the vertex set $K_0$ to be a
singleton, even without extensionality.
Conversely every one-vertex chosen Kan complex carries the specified
extensional structure. For every such model $K$ the relation
$\mathrm{TheoryEq}_K(M,N)$ holds for \emph{all} terms $M,N$, and there
is a semantic $1$-cell between their denotations in every environment.
\end{proposition}
\begin{proof}
The reflexivity law is $\mathsf F(\mathsf G(f))(x)=f(x)$ for every
$f:K_0\to K_0$, so $\mathsf F$ maps $K_0$ onto $K_0^{K_0}$. Suppose
$u\ne v$ belong to $K_0$. The map $K_0^{K_0}\to2^{K_0}$ to the power
set, sending $f$ to $f^{-1}(u)$, is onto, since each subset is the
preimage of $u$ under a function with values in $\{u,v\}$. Composing it
with $\mathsf F$ would give a surjection $K_0\to2^{K_0}$, contradicting
Cantor's theorem. If $K_0$ is empty, $K_0^{K_0}$ has one element and
$\mathsf G$ has no value on it. For a singleton the two maps are unique
and both laws hold. Every valuation and term then give the same vertex,
whose degenerate edge supplies the last assertion.
\end{proof}

The distinct closed normal forms $\lambda x.x$ and
$\lambda x.\lambda y.x$ are inconvertible by the Church--Rosser theorem
\cite{barendregt} but agree in every such model. For the set $\Lambda$
of terms this gives
\[
 \{(M,N): \text{for every }K\text{ and }\val\text{ there is an edge }\,
 \llbracket M\rrbracket_\val\to\llbracket N\rrbracket_\val\}
   =\Lambda\times\Lambda ,
\]
where $K$ ranges over the models of Proposition~\ref{prop:collapse}.
This proves strictness for the relation obtained by asking only for
the existence of an edge, even on closed terms. It says nothing about
lifting a specified higher witness, as in \cite[Theorem~3.3]{recursive}.

The distinction matters for the separation example invoked in
\cite[Remark~2.5]{recursive}. For a fixed forward span the witnesses
in \cite[Theorem~8.7 and Remark~8.8]{recursive} are interpreted as
distinct points. A connecting $1$-cell in the tower of
\cite[Remark~7.6]{recursive} would have to be an equality of points.
A carrier with these distinct points cannot satisfy the full-function
hypothesis of Proposition~\ref{prop:collapse}. That proposition
therefore gives no obstruction to the stated fixed-span separation
in its own interpretation.

\paragraph{Which comparisons come from the vertex?}
Let $K$ be a model as in Proposition~\ref{prop:collapse}, and write $e$
for the degenerate edge at its vertex. Consider the interpretation in which a generating
step in either direction is sent to $e$ and a sequence includes a
terminal reflexivity. Its edge for length $k$ is given recursively by
\[
 \ell_0=e,\qquad \ell_{k+1}=e\st\ell_k .
\]
For $\tau\in\Tri(p,m,q)$ we have $[Jm]=[Jp][Jq]$ in the fundamental
group. Each $\ell_k$ is therefore null-homotopic, as is any edge built
from $e$ by compositions and triangle inversions, and every pair of
such edges has a comparison torsor under $\pi_2(|K|,*)$ by
Theorem~\ref{thm:pi2}.

The $\ell_k$ are loops at the generator already on the universal input
of shape $\Delta^0$. Every uniform comparison between two such recipes
therefore has the class of Proposition~\ref{prop:point-origin}, and
this applies to the structural cells after substitution of these
inputs. Here uniformity means that
the recipes are defined on all pointed chosen Kan complexes, as in
Proposition~\ref{prop:point-origin}. The free complex on a vertex
itself has more than one vertex.

For example, in $\Sings S^2$ with the fillers of
Example~\ref{ex:nonzero-unitor}, consider the one-step and two-step
reductions of $(\lambda x.y)((\lambda z.z)w)$ to $y$. Their edges
$\ell_1=e\st e$ and $\ell_2=e\st(e\st e)$ are both equal to $e$ in
this complex. The uniform comparison
$\lu(\ell_1)^{-1}:\ell_1\Rightarrow\ell_2$ takes the value
$\lu(e)^{-1}$, whose class differs from that of $\rho_e$ by a generator
of $\pi_2(S^2)$. The degenerate cell $\rho_e$ also compares the two
edges in this complex, and it lies in a different class.

For another instance take $G$ trivial in
Section~\ref{sub:group-example}. The resulting complex $\EM(C,2)$ has
one vertex, one edge $e$, and a triangle for every element of $C$, so
every abelian group occurs as the group of comparison classes for the
same pair of reductions. In the diamond reducing
$(\lambda x.x)((\lambda z.z)y)$ to $y$ in either order, all paths are $e$ and the comparison
classes are labelled by $C$. If the chosen triangle for $(e,e)$ has
label $z$, the comparison tetrahedron of either unit comparison has
labels $(0,z',0,z)$, where $z'$ is the label of the unit comparison,
and the cocycle equation gives $z'=-z$. These labels are determined by
the carrier and its fillers. They do not record which redex was
contracted first.

\paragraph{The front-seed application.}
Assigning $\omega_1,\omega_2$ from Theorem~\ref{thm:natural-seeds}
defines a section of the functor forgetting these two operations,
with strict maps preserving the operations as morphisms upstairs.
The section restricts to the one-vertex models above. In the terminology
of \cite[Definition~6.1, p.~11]{recursive}, $\omega_1$ supplies the
mixed comparison with the bracketing in \eqref{eq:seed-boundaries},
and $\omega_2$ contracts the front loop on $q\st(r\st s)$ before
left whiskering. These are the data asked for in
\cite[Remark~6.9, p.~14]{recursive} when the operations and the
front face are those of Section~\ref{sec:recipes}. Their precise
simplicial boundaries matter. A description of the target edge alone
does not identify a chosen loop on it. Appendix~\ref{app:lean}
gives the hypotheses for a horn interface with extra facets.

\subsection{Homotopy partial orders and the full function complex}\label{sub:chpo}

We now use the morphism spaces of \cite{kinfty}. For an $\infty$-category $\widehat K$
and vertices $x,y$, the space of morphisms $\widehat K(x,y)$ is the
fiber over $(x,y)$ of the map
$(s,t)\colon\Fun(\Delta^1,\widehat K)\to\widehat K\times\widehat K$
that sends an edge to its source and target
\cite[Definition~2.11, p.~8]{kinfty}. According to
\cite[Definition~3.4, p.~17]{kinfty}, the largest Kan complex
$K\subseteq\widehat K$ is a \emph{homotopy partial order} (h.p.o.) if
$(s,t)$ is a $(-1)$-truncated fibration. By
\cite[Definitions~3.1 and~3.3, p.~17]{kinfty}, a Kan complex is
$(-1)$-truncated if it is empty or contractible, and a Kan fibration is
$(-1)$-truncated if its fibers are. The remark that follows the
definition restates it as the condition that $\widehat K(x,y)$ be
contractible or empty for all $x,y\in K$
\cite[Remark~3.1, pp.~17--18]{kinfty}, and
\cite[Definition~2.30, p.~20]{domain-equations} takes that condition as
the definition. A c.h.p.o.\ is an h.p.o.\ with a minimum element and
suprema of directed subsets
\cite[Definition~3.6, p.~18]{kinfty},
\cite[Definition~2.31, p.~20]{domain-equations}.

All of these formulations imply the following hypothesis on a pair
$K\subseteq\widehat K$, and it is all we use.
\begin{equation}\label{eq:hpo}
\parbox{0.86\textwidth}{$K$ is the largest Kan complex contained in an
$\infty$-category $\widehat K$, and for every vertex $x$ of $K$ the
fiber $\widehat K(x,x)$ of $(s,t)$ over $(x,x)$ is weakly
contractible.}
\end{equation}
The fiber $\widehat K(x,x)$ contains the degenerate edge at $x$, so for
$y=x$ the alternative ``empty'' does not occur. We use only the fibers
over the pairs $(x,x)$ with $x$ a vertex of $K$, and no other property
of the map $(s,t)$.

\begin{remark}[The fibration clause]\label{rem:fibration-clause}
The map $(s,t)$ is a Kan fibration if and only if $\widehat K$ is a Kan
complex. If $\widehat K$ is a Kan complex, $(s,t)$ is restriction along
$\partial\Delta^1\hookrightarrow\Delta^1$ and is a Kan fibration
\cite[Tag~00TM]{kerodon}. Conversely, let $f\colon x\to y$ be an edge
of $\widehat K$ and suppose that $(s,t)$ is a Kan fibration. The pair
$(s_0y,f)$ is an edge of $\widehat K\times\widehat K$ from $(y,x)$ to
$(y,y)$, and $s_0y$ is a vertex of $\Fun(\Delta^1,\widehat K)$ over
$(y,y)$. A lift of this edge ending at $s_0y$ is a square
$\Delta^1\times\Delta^1\to\widehat K$ from an edge $g\colon y\to x$ to
$s_0y$, with sides $s_0y$ and $f$. It shows that $f\circ g$ is
homotopic to the identity of $y$. Every morphism of $\widehat K$ then
has a right inverse in the homotopy category, so every morphism is an
isomorphism, and $\widehat K$ is a Kan complex by Joyal's theorem
\cite[Corollary~1.4, p.~209]{joyal}, quoted as
\cite[Theorem~2.2, p.~8]{kinfty}. Read with the definition of a
$(-1)$-truncated Kan fibration, Definition~3.4 of \cite{kinfty}
therefore forces $\widehat K=K$. Read through Remark~3.1 there, it
constrains only the fibers. Hypothesis \eqref{eq:hpo} holds under
either reading, and Proposition~\ref{prop:hpo-discrete} does not depend
on the choice.
\end{remark}

\begin{proposition}[Homotopy partial orders are homotopically discrete]\label{prop:hpo-discrete}
Let $K\subseteq\widehat K$ satisfy \eqref{eq:hpo}. Then
$\pi_n(|K|,x)=0$ for every vertex $x$ of $K$ and every $n\geq1$, and
every component of $|K|$ is contractible. Any two parallel edges of $K$
are compared by a $2$-cell that is unique up to $\simeq_3$.
\end{proposition}
\begin{proof}
\emph{Step 1: $K$ is the core of $\widehat K$.} Let
$\widehat K^{\simeq}\subseteq\widehat K$ consist of the simplices all
of whose edges are isomorphisms of $\widehat K$, that is, become
invertible in the homotopy category. Every edge of a Kan complex
$L\subseteq\widehat K$ is an isomorphism of $\widehat K$, because the
triangles of $L$ that exhibit its inverses are triangles of
$\widehat K$. Hence $L\subseteq\widehat K^{\simeq}$. Conversely
$\widehat K^{\simeq}$ is an $\infty$-category: a filler in $\widehat K$
of an inner horn of dimension at least three has no new edges, and the
new edge of a filler of an inner $2$-horn is a composite of
isomorphisms. All its morphisms are isomorphisms in it, since the
triangles of $\widehat K$ exhibiting an inverse have invertible edges.
By Joyal's theorem \cite[Corollary~1.4, p.~209]{joyal},
\cite[Theorem~2.2, p.~8]{kinfty} it is a Kan complex. Therefore
$K=\widehat K^{\simeq}$.

\emph{Step 2: the fiber of the endpoint map of $K$.} For a vertex $x$
of $K$ let $\Hom_K(x,x)\subseteq\widehat K(x,x)$ be the fiber over
$(x,x)$ of $(s,t)\colon\Fun(\Delta^1,K)\to K\times K$. An $n$-simplex
of $\widehat K(x,x)$ is a map
$\sigma\colon\Delta^1\times\Delta^n\to\widehat K$ that is constant at
$x$ on $\{0\}\times\Delta^n$ and on $\{1\}\times\Delta^n$. Its vertices
are the edges $\sigma_i=\sigma|_{\Delta^1\times\{i\}}$. For $i\leq j$,
the triangles of $\Delta^1\times\Delta^n$ with vertices
$(0,i),(0,j),(1,j)$ and $(0,i),(1,i),(1,j)$ have one degenerate edge
each, and they show that the edge of $\sigma$ from $(0,i)$ to $(1,j)$
has the same class in the homotopy category of $\widehat K$ as
$\sigma_j$ and as $\sigma_i$. All edges of $\sigma$ are of this kind or
degenerate. By Step~1, $\sigma$ lies in $\Hom_K(x,x)$ if and only if
this common class is invertible. In particular the vertices of a
simplex of $\widehat K(x,x)$ either all lie in $\Hom_K(x,x)$ or all lie
outside it, so $\Hom_K(x,x)$ is a union of connected components of the
simplicial set $\widehat K(x,x)$. The latter is weakly contractible by
\eqref{eq:hpo}, hence connected, and $\Hom_K(x,x)$ contains $s_0x$.
Therefore $\Hom_K(x,x)=\widehat K(x,x)$ is weakly contractible.

\emph{Step 3: the path fibration.} Let $P$ be the fiber over $x$ of
evaluation at $0$, $\Fun(\Delta^1,K)\to K$. This evaluation is a
trivial Kan fibration, since $K$ is a Kan complex and
$\{0\}\hookrightarrow\Delta^1$ is a monomorphism and a weak
equivalence, so $P$ is a contractible Kan complex. Evaluation at $1$
restricts to a Kan fibration $P\to K$, the pullback of
$\Fun(\Delta^1,K)\to K\times K$ along $\{x\}\times K$
\cite[Tag~00TM]{kerodon}. Its fiber over $x$ is $\Hom_K(x,x)$. The long
exact sequence of this fibration at the base points $s_0x$ and $x$
\cite[Lemma~I.7.3]{goerss-jardine} contains
\[
 \pi_n(P,s_0x)\to\pi_n(K,x)\to\pi_{n-1}(\Hom_K(x,x),s_0x),
 \qquad n\geq1 ,
\]
with both outer terms trivial by Step~2. Hence $\pi_n(K,x)$ is trivial
for $n\geq1$. For $n=1$ exactness means that $\pi_1(K,x)$ acts on
$\pi_0$ of the fiber and that the stabilizer of the base component is
the image of $\pi_1(P,s_0x)$. Here $\pi_0$ of the fiber is a point, so
the stabilizer is the whole group, and it is the image of the trivial
group. Since the homotopy
groups of a Kan complex are those of its realization, every component
of the CW complex $|K|$ has trivial homotopy groups and is
contractible. For parallel edges $p,q$ the paths $Jp,Jq$ are then
homotopic relative to endpoints, and Theorem~\ref{thm:pi2} with
$\pi_2=0$ gives the last assertion.
\end{proof}

\begin{corollary}[The order hypothesis and higher homotopy]\label{cor:kinfty}
Let $K$ be a Kan complex that is an h.p.o.\ in the sense of
\cite[Definition~3.4]{kinfty}, with respect to some $\infty$-category
$\widehat K$, and in particular let $K$ be any c.h.p.o.\ in the sense
of \cite[Definition~3.6]{kinfty}. Then $\pi_n(K,x)=0$ for every vertex
$x$ and every $n\geq1$, where $\pi_n(K,x)=\pi_n(|K|,x)$ as in
\cite[Definition~4.1, p.~31]{kinfty}. Consequently $K$ is not a
non-trivial Kan complex in the sense of
\cite[Definition~4.2, p.~31]{kinfty}.
\end{corollary}
\begin{proof}
The pair $K\subseteq\widehat K$ satisfies \eqref{eq:hpo}, as explained
before Remark~\ref{rem:fibration-clause}. Apply
Proposition~\ref{prop:hpo-discrete}. Condition~2 of
\cite[Definition~4.2]{kinfty} requires, for each $n\geq1$, a vertex $x$
of $K$ with $\pi_n(K,x)$ nontrivial. The groups in that condition are
those of $K$ itself by \cite[Definition~4.1]{kinfty}, and no group of
$\widehat K$ enters.
\end{proof}

\paragraph{Application to the tower in \cite{kinfty}.}
At the base, \cite[Example~4.1 and Definitions~4.3 and~4.5,
pp.~31--32]{kinfty} starts with $N=\coprod_{n<\omega}S^n$, calls
$N^+=\langle N\cup\{\bot_0\}\rangle$ a c.h.p.o.\ and sets
$\Kst_0=N^+$, $\Kst_{n+1}=[\Kst_n\to\Kst_n]$. Step~2 of the proof of
\cite[Proposition~4.4, p.~36]{kinfty} uses a nonzero
$\pi_n(\Kst_0,x_0)$ coming from $S^n$ for each $n\geq1$.
Already at this stage the two requirements are incompatible if they
refer to the same Kan complex.

At the limit, the construction in \cite[Remark~3.7, pp.~25--26,
and Proposition~4.1, p.~33]{kinfty} gives $\Kst_\infty$ the structure of a c.h.p.o.\
and of a homotopy Scott domain. The latter includes the former by
\cite[Definition~3.12, p.~28]{kinfty}. Proposition~4.4
\cite[pp.~35--36]{kinfty} also calls $\Kst_\infty$ a non-trivial
homotopy $\lambda$-model, which by Definition~4.4
\cite[p.~32]{kinfty} requires non-triviality as a Kan complex.
Corollary~\ref{cor:kinfty} precludes that conjunction independently
of how the transition maps are constructed.

The distinction between a subcomplex and the core is essential.
A sphere may lie inside a contractible complex. For $n\geq2$, the
sphere component of $\Sing(|\partial\Delta^n|)\amalg\{0\}$ in
\cite[Remark~3.2, p.~18]{kinfty} has nonzero $\pi_{n-1}$, so the
displayed union cannot itself be the core under \eqref{eq:hpo}.
Merely including it in an ambient category would give no such
contradiction. Infinitely many components are compatible with
\eqref{eq:hpo}. The argument leaves reflexivity open and does not
apply to homotopy data assigned separately to an ordered set.

\paragraph{The full function complex.}
If the function object is instead the full simplicial function complex
$K^K$, the conclusion concerns the homotopy type of the entire carrier.

\begin{proposition}[The full simplicial function complex]\label{prop:full-map}
If $K$ is a Kan complex and a simplicial map $K\to K^K$ is surjective
on path components, then $K$ is contractible. In particular this holds
if $K^K$ is a homotopy retract of $K$.
\end{proposition}
\begin{proof}
If $K$ were empty, $K^K$ would be a point and the map would not be
surjective. Put $C=\pi_0K$. If $C$ contains two distinct classes, fix a
vertex in each. For every subset of $C$, the projection $K\to C$ onto
the discrete simplicial set, followed by the characteristic function of
the subset with these two vertices as values, is a simplicial
endomorphism of $K$. Different subsets induce different maps on
components and therefore different elements of $\pi_0(K^K)$. The set
$\pi_0(K^K)$ thus admits a surjection onto the power set of $C$, and a
surjection $C\to\pi_0(K^K)$ would contradict Cantor's theorem. So $C$
is a singleton, and the given surjection makes $K^K$ connected. The
identity of $K$ and a constant map lie in the same component of the
Kan complex $K^K$ and are therefore joined by an edge. Its adjoint
$K\times\Delta^1\to K$ is a contraction.
\end{proof}

The component argument is an instance of the diagonal obstruction
to full function objects \cite{lawvere}. The contraction uses the
identity as a point of the full mapping complex.

\subsection{A term-separating variant with admissible functions}\label{sub:term-model}

The collapse in Proposition~\ref{prop:collapse} depends on admitting all
endofunctions of the vertex set. It does not occur when the function
object is restricted to a suitable set of functions.

\begin{definition}[Vertex models with admissible functions]\label{def:vertex-model}
A \emph{vertex model with admissible functions} consists of a set $D$,
a set $\mathcal A\subseteq D^D$ of \emph{admissible} functions, and
mutually inverse bijections $\mathsf F\colon D\to\mathcal A$ and
$\mathsf G\colon\mathcal A\to D$, such that the following recursion
defines $\llbracket M\rrbracket_\val\in D$ for every $\lambda$-term $M$
and every valuation $\val$ of the variables in $D$:
\[
 \llbracket x\rrbracket_\val=\val(x),\qquad
 \llbracket MN\rrbracket_\val
   =\mathsf F(\llbracket M\rrbracket_\val)(\llbracket N\rrbracket_\val),
 \qquad
 \llbracket\lambda x.M\rrbracket_\val
   =\mathsf G\bigl(d\mapsto\llbracket M\rrbracket_{\val[x\mapsto d]}\bigr).
\]
The requirement is that the function
$d\mapsto\llbracket M\rrbracket_{\val[x\mapsto d]}$ be admissible for
all $M$, $x$ and $\val$.
\end{definition}

The models of Proposition~\ref{prop:collapse} are the case
$\mathcal A=D^D$ on vertices.

\begin{proposition}[Soundness and the term model]\label{prop:term-model}
\begin{enumerate}[label=\textup{(\roman*)},leftmargin=2.4em,itemsep=0.1em]
\item In every vertex model with admissible functions
 \textup{(}Definition~\ref{def:vertex-model}\textup{)},
 $\beta\eta$-convertible terms have the same denotation at every
 valuation.
\item Let $\Tm$ be the set of $\lambda$-terms on countably many
 variables modulo $\beta\eta$-conversion, and let
 \[
  \mathcal A=\{f_d\mid d\in\Tm\},\qquad f_{[M]}([N])=[MN],\qquad
  \mathsf F(d)=f_d .
 \]
 Then $(\Tm,\mathcal A,\mathsf F,\mathsf F^{-1})$ is a vertex model
 with admissible functions, and
 $\llbracket M\rrbracket_{\val_0}=[M]$ for the valuation
 $\val_0(z)=[z]$.
\end{enumerate}
Consequently, for any class of vertex models with admissible functions
that contains $\Tm$, two terms have the same denotation in every member
at every valuation if and only if they are $\beta\eta$-convertible.
\end{proposition}
\begin{proof}
(i) The denotation $\llbracket M\rrbracket_\val$ depends only on the
values of $\val$ at the free variables of $M$, it is invariant under
renaming of bound variables, and
$\llbracket M[N/x]\rrbracket_\val
=\llbracket M\rrbracket_{\val[x\mapsto\llbracket N\rrbracket_\val]}$.
All three statements follow by induction on $M$, as for the
environment models of \cite{barendregt}. For a
$\beta$-redex, $\mathsf F\circ\mathsf G=\id$ gives
\[
 \llbracket(\lambda x.M)N\rrbracket_\val
 =\llbracket M\rrbracket_{\val[x\mapsto\llbracket N\rrbracket_\val]}
 =\llbracket M[N/x]\rrbracket_\val .
\]
For an $\eta$-redex with $x$ not free in $M$,
$\mathsf G\circ\mathsf F=\id$ gives
$\llbracket\lambda x.Mx\rrbracket_\val
=\mathsf G(\mathsf F(\llbracket M\rrbracket_\val))
=\llbracket M\rrbracket_\val$. Equality of denotations at all
valuations is preserved by application, and by abstraction because the
two body functions are then equal. Induction on the derivation of a
conversion proves (i).

(ii) Each $f_d$ is well defined because conversion is a congruence, and
$\mathsf F$ is onto by the definition of $\mathcal A$. If
$f_{[M]}=f_{[N]}$, evaluate at $[z]$ for a variable $z$ free in neither
term, abstract over $z$, and apply $\eta$ to get $[M]=[N]$. So
$\mathsf F$ is a bijection. For a valuation $\val$ in $\Tm$ choose
representatives of the classes $\val(z)$. We show by induction on $M$
that the recursion is defined and that $\llbracket M\rrbracket_\val$ is
the class of the term obtained from $M$ by substituting these
representatives simultaneously for its free variables, avoiding
capture. This class does not depend on the representatives, by
congruence. Variables and applications are immediate from the
definitions. For $\lambda x.P$, rename the binder to a variable $y$
that occurs neither in $P$ nor in the representatives used for the
other free variables, and let $Q$ be the renamed body after
substituting those representatives. By the induction hypothesis for
$P$,
\[
 \llbracket P\rrbracket_{\val[x\mapsto[N]]}
   =[Q[N/y]]=[(\lambda y.Q)N]
   =f_{[\lambda y.Q]}([N])
\]
for every term $N$. The body function is therefore the admissible
function $f_{[\lambda y.Q]}$, and its image under $\mathsf F^{-1}$ is
$[\lambda y.Q]$, the class of the substituted term. Taking the
variables themselves as representatives for $\val_0$ gives
$\llbracket M\rrbracket_{\val_0}=[M]$.

The last statement follows from (i) in one direction and from the
valuation $\val_0$ in $\Tm$ in the other.
\end{proof}

\begin{example}[Comparison groups over distinct term denotations]\label{ex:admissible}
Given any family of abelian groups $(C_d)_{d\in\Tm}$, put
$K=\coprod_{d\in\Tm}\EM(C_d,2)$. Its vertex set is $\Tm$, and it is a
Kan complex, since every horn is connected and lies in one summand.
Use the model of Proposition~\ref{prop:term-model} on its vertices. By
part~(i) of that proposition the two sides of a generating reduction
have the same denotation, and we interpret the reduction by the
degenerate edge there, which is the only edge of its summand. Fill
every horn whose faces are all degenerate at a vertex by the degenerate
simplex and choose the other fillers arbitrarily. The operations of
Section~\ref{sec:recipes} then send constant inputs to constant cells.

Take the two reductions of $(\lambda x.x)((\lambda z.z)M)$ to $M$ for a
closed term $M$, contracting the outer or the inner redex first. Both
are interpreted in the summand at $[M]$. By the cocycle calculation in
Section~\ref{sub:group-example}, the comparison classes between the two
interpreted paths form the group $C_{[M]}$, with the degenerate
triangle as zero. Taking $C_{[\lambda x.x]}=\mathbb Z$ and
$C_{[\lambda x.\lambda y.x]}=0$ gives different groups of comparison
classes for two closed instances of the same reduction diagram.
\end{example}

The term model distinguishes $\lambda x.x$ from $\lambda x.\lambda y.x$,
which the models of Proposition~\ref{prop:collapse} cannot do. In this
variant the $\lambda$-structure acts on vertices only and imposes no
condition on higher simplices, so every Kan complex with vertex set
$\Tm$ carries it. This is why the comparison groups in
Example~\ref{ex:admissible} can be prescribed independently for
distinct classes $d$, while convertible terms necessarily index the
same group. Both reduction orders give the same edge there, and their
constant comparison is zero. An extension of the $\lambda$-structure to
higher simplices would also require an action of abstraction and
application on the cells of the summands.

\section{Conclusion}\label{sec:conclusion}

The universal input separates two questions about prescribed faces.
Existence depends on the class of a sphere in the free complex. On a
weakly contractible input the entire space of natural choices is
contractible. For mixed whiskering and the pentagon, coning the
defining horns gives actual choices by \eqref{eq:cone-output}.
After evaluation in a particular complex there can be other comparison
classes. The route formula \eqref{eq:decorated} detects them by their
leaf tracks, and Theorem~\ref{thm:pi2} measures their differences in
$\pi_2$. This last distinction disappears for the cores satisfying
\eqref{eq:hpo}, even when they have many components.

\section*{Funding}

This research received no specific grant from any funding agency in the
public, commercial, or not-for-profit sectors.

\section*{Competing interests}

The authors declare no competing interests.

\section*{Data availability}

The simplicial recipes and proofs are given in the text. A separate
Lean~4 artifact is registered with Palomar \cite{palomar-coherence}.
It checks five statements, including the existence and uniqueness of
the prescribed recipe and its unitors, the bigroupoid laws up to
\texttt{Equal3}, and the existence of mixed-whiskering and pentagon
witness families with prescribed faces that are preserved by
filler-preserving maps. These witness statements concern existence
and strict preservation, not the particular coning formulas used in
Theorem~\ref{thm:natural-seeds}. The other two statements are a
fixed-shell comparison and a separate horn statement for ordinary
simplicial sets. The registration does not cover the general
prescribed-boundary theorem (Theorem~\ref{thm:main}) or the manuscript
as a whole. The historical Lean formalization of the motivating
semantics is archived separately on Zenodo \cite{lean-archive}.
No new dataset was generated.

\section*{Acknowledgements}

\begin{raggedright}
Arthur F. Ramos used OpenAI Codex and Anthropic's Claude via Claude
Code for mathematical review and editing. Codex also assisted with
reference checks and proof revisions. The authors take responsibility
for the manuscript and
its mathematical accuracy.\par
\end{raggedright}

\appendix
\section{The horn-boundary dictionary}\label{app:boundaries}

Table~\ref{tab:horns} records the faces of the basic constructor horns
in increasing index order. A dash marks the missing face, which is
named in the sixth column. Path $2$-cells are regarded as triangles via
\eqref{eq:path2}.
For known faces $i<j$ the compatibility equation is $d_iD_j=d_{j-1}D_i$.
The last column lists the common edge for each known pair, in
lexicographic order of the pairs.

\begin{table}[!htb]
\centering\small
\setlength{\tabcolsep}{4pt}
\begin{tabular}{lllllll}
\toprule
Recipe & $D_0$ & $D_1$ & $D_2$ & $D_3$ & Missing face & Common edges\\
\midrule
Vertical & $\varepsilon_b$ & $\theta$ & -- & $\eta$ & $\eta\vcomp\theta$ & $e_b,e_b,q$\\
Inverse & $\varepsilon_b$ & -- & $\rho_p$ & $\eta$ & $\eta^{-1}$ & $e_b,e_b,p$\\
Comparison & $\rho_q$ & -- & $\tau_2$ & $\tau_1$ & $\cmp(\tau_1,\tau_2)$ & $q,q,p$\\
Left whisker & $\eta$ & -- & $\tau_{r,q}$ & $\tau_{r,p}$ & $\wl(r,\eta)$ & $q,p,r$\\
Right triangle & $s_0r$ & $\tau_{p,r}$ & -- & $\eta^{-1}$ & $U(\eta,r)$ & $r,e_b,p$\\
Associator triangle & $\tau_{q,r}$ & $\tau_{p\st q,r}$ & -- & $\tau_{p,q}$ & $V(p,q,r)$ & $r,q,p\st q$\\
\bottomrule
\end{tabular}
\caption{Faces and common edges of the basic constructor horns.}\label{tab:horns}
\end{table}

\paragraph{The track of the front face.}
We compute the track of $F$ directly from the two back triangles. This
gives the pointwise existence of the second seed without
Theorem~\ref{thm:principle}. Use the labelled word
$\mathbf p=(p,q,r,s)$ of Section~\ref{sub:seed-inputs} and the
expressions of Definition~\ref{def:expressions} with $n=4$. An
expression $E$ of type $(i,j)$ is an expression on $j-i$ slots for the
subword $(p_{i+1},\ldots,p_j)$, after renumbering, and we write
$\mathbf x_E$ for this subword and
$u_E\colon W(\mathbf x_E)\Rightarrow J\ev E$ for the comparison
\eqref{eq:u}. For a formal unit the subword is empty and $u_E$ is the
identity track of a constant path. For consecutive subwords
$\mathbf x,\mathbf y$ let
\[
 \mathrm{sp}_{\mathbf x,\mathbf y}\colon W(\mathbf x\mathbf y)
 \Longrightarrow W(\mathbf x)\otimes W(\mathbf y)
\]
be the track of the linear path of schedules from the equal-time
traversal of the combined word to the traversal of the two words on the
two half intervals.

We label each edge of the simplices below by an expression whose
evaluation is that edge. A degenerate edge introduced by a recipe is
labelled by a formal unit. Let $\tau$ be a triangle whose edges $01$,
$12$ and $02$ have labels $E_1$, $E_2$ and $E_3$, of types $(i,j)$,
$(j,l)$ and $(i,l)$, with subwords $\mathbf x$, $\mathbf y$ and
$\mathbf x\mathbf y$. Its \emph{defect} is
\[
 \xi_\tau=\mathrm{sp}_{\mathbf x,\mathbf y}\vcomp(u_{E_1}\otimes u_{E_2})
   \vcomp\trk_\tau\vcomp u_{E_3}^{-1}\ \in\ \Aut W(\mathbf x\mathbf y),
\]
and $\tau$ is \emph{normalized} for these labels if $\xi_\tau=1$. Three
kinds of triangles are normalized.
\begin{enumerate}[label=\textup{(\alph*)},leftmargin=2.4em,itemsep=0.1em]
\item A composition triangle $\tau_{\ev E_1,\ev E_2}$, for the labels
 $E_1$, $E_2$ and $(E_1,E_2)$. Indeed
 $u_{(E_1,E_2)}=\rs_{(E_1,E_2)}\vcomp(v_{E_1}\otimes v_{E_2})\vcomp
 c_{\ev E_1,\ev E_2}$ by \eqref{eq:u}, and
 $\mathrm{sp}\vcomp(\rs_{E_1}\otimes\rs_{E_2})=\rs_{(E_1,E_2)}$ by
 interpolation of schedules.
\item The cell $z\colon\ev E\Rightarrow\ev E'$ of a structural route
 from $E$ to $E'$, of type $(i,j)$, for the labels $E$, $\one_j$ and
 $E'$. Indeed $\trk_z=R_{J\ev E}\vcomp Jz$ by
 \eqref{eq:unit-normalization}, naturality of $R$ moves $u_E$ across
 the unitor, $\mathrm{sp}\vcomp R=1$ by interpolation of schedules,
 and $u_E\vcomp Jz\vcomp u_{E'}^{-1}=1$ by \eqref{eq:decorated}. The
 case of the empty route is the degenerate triangle $s_1\ev E$.
\item The degenerate triangle $s_0\ev E$, for the labels $\one_i$, $E$
 and $E$, by $\trk_{s_0\ev E}=L_{J\ev E}$, naturality of $L$, and
 interpolation of schedules.
\end{enumerate}

\begin{lemma}[Propagation across a tetrahedron]\label{lem:face-propagation}
Label the edges $ij$ of a tetrahedron by expressions whose evaluations
are the actual edges, so that for $i<j<k$ the subword of $ik$ is the
concatenation of the subwords of $ij$ and $jk$. Write $\xi_{ijk}$ for
the defect of the face with vertices $i<j<k$. Then
\begin{equation}\label{eq:defects}
 \widehat\xi_{012}\vcomp\xi_{023}=\widehat\xi_{123}\vcomp\xi_{013},
\end{equation}
where $\widehat\xi_{012}$ and $\widehat\xi_{123}$ are $\xi_{012}\otimes1$
and $1\otimes\xi_{123}$, conjugated by the appropriate $\mathrm{sp}$ into
automorphisms of the traversal of the whole word. Consequently, if
three faces are normalized, so is the fourth.
\end{lemma}
\begin{proof}
Write $\mathbf x,\mathbf y,\mathbf z$ for the subwords of $01$, $12$
and $23$, and $u_{ij}$ for the comparison $u$ of the label of $ij$.
Substitute
$\trk_{ijk}=(u\otimes u)^{-1}\vcomp\mathrm{sp}^{-1}\vcomp\xi_{ijk}\vcomp u$
into \eqref{eq:tetrahedron}. By interchange and naturality of $\Asc$,
the inverses of $u_{01}$, $u_{12}$, $u_{23}$ form a common prefix and $u_{03}$
a common suffix of the two sides. Cancelling them leaves
\[
 (\mathrm{sp}_{\mathbf x,\mathbf y}^{-1}\otimes1)\vcomp(\xi_{012}\otimes1)
  \vcomp\mathrm{sp}_{\mathbf x\mathbf y,\mathbf z}^{-1}\vcomp\xi_{023}
 =\Asc\vcomp(1\otimes\mathrm{sp}_{\mathbf y,\mathbf z}^{-1})
  \vcomp(1\otimes\xi_{123})\vcomp\mathrm{sp}_{\mathbf x,\mathbf y\mathbf z}^{-1}
  \vcomp\xi_{013}.
\]
Put $\widehat\xi_{012}=\mathrm{sp}_{\mathbf x\mathbf y,\mathbf z}\vcomp
(\xi_{012}\otimes1)\vcomp\mathrm{sp}_{\mathbf x\mathbf y,\mathbf z}^{-1}$
and $\widehat\xi_{123}=\mathrm{sp}_{\mathbf x,\mathbf y\mathbf z}\vcomp
(1\otimes\xi_{123})\vcomp\mathrm{sp}_{\mathbf x,\mathbf y\mathbf z}^{-1}$.
The composites $(\mathrm{sp}_{\mathbf x,\mathbf y}^{-1}\otimes1)\vcomp
\mathrm{sp}_{\mathbf x\mathbf y,\mathbf z}^{-1}$ and
$\Asc\vcomp(1\otimes\mathrm{sp}_{\mathbf y,\mathbf z}^{-1})\vcomp
\mathrm{sp}_{\mathbf x,\mathbf y\mathbf z}^{-1}$ reparametrize the same
path, so they agree by interpolation of schedules. Cancelling them
gives \eqref{eq:defects}. If $\widehat\xi_{012}=1$ then
$\xi_{012}\otimes1=1$, and so $\xi_{012}=1$, because concatenation with a
fixed path induces an equivalence of endpoint path groupoids, with
quasi-inverse given by concatenating its reverse. The same holds for
$\xi_{123}$.
\end{proof}

Apply Lemma~\ref{lem:face-propagation} first to the tetrahedra defining
$V(p\st q,r,s)$, $w(q,r,s)$ and $U(\ass(p,q,r),s)$. In the first two,
the three known faces are composition triangles and are normalized by
(a). In the third, with vertices $0,1,2,3$, the face
$\ass(p,q,r)^{-1}$ on $012$ is normalized for the labels
$(\langle1\rangle,(\langle2\rangle,\langle3\rangle))$, $\one_3$ and
$((\langle1\rangle,\langle2\rangle),\langle3\rangle)$ by (b), the face
$s_0s$ on $123$ by (c), and the composition triangle on $023$ by (a).
Then apply the lemma to the two back-triangle horns of
Section~\ref{sub:seed-inputs}, whose known faces are composition
triangles and the three triangles just treated. Both back triangles
are thus normalized for the same labels: $\langle1\rangle$ on the edge
$p$, $(\langle2\rangle,(\langle3\rangle,\langle4\rangle))$ on the edge
$Q$, and
$(((\langle1\rangle,\langle2\rangle),\langle3\rangle),\langle4\rangle)$
on the diagonal $P_0$. Hence $\trk_{\Delta_i}=\trk_{\Delta_o}$. In $S$,
\eqref{eq:tetrahedron} reads
\[
 (\trk_{\Delta_i}\otimes1)\vcomp\trk_{\rho_{P_0}}
 =\Asc_{Jp,JQ,e_y}\vcomp(1\otimes\trk_F)\vcomp\trk_{\Delta_o}.
\]
With $\trk_{\rho_{P_0}}=R_{JP_0}$, $\trk_F=R_{JQ}\vcomp JF$ from
\eqref{eq:unit-normalization}, naturality of $R$ and
\eqref{eq:ambient-right}, both sides begin with $R_{Jp\otimes JQ}$, and
removing it gives
$\trk_{\Delta_i}=(1_{Jp}\otimes JF)\vcomp\trk_{\Delta_o}$. Cancelling
$\trk_{\Delta_o}$ and using that left whiskering by $Jp$ is faithful
gives $JF=1_{JQ}$, and Proposition~\ref{prop:reflection} turns this
into a witness for \eqref{eq:fs2}.

\section{The pentagon and the front contraction}\label{app:conversion}

The two routes are those of \cite[Definition~6.2, p.~12]{recursive}.
For the direction from a contraction to a pentagon compare
\cite[Lemma~6.5, p.~13]{recursive}. We give both constructions for
the specific front face $F$ of this paper.
We use the edges and
cells of Section~\ref{sub:seed-inputs} and the two routes
\eqref{eq:pentagon-short} and \eqref{eq:pentagon-long}, which are cells
$P_0\Rightarrow P_4$.

Let $\Theta=\cmp(\Delta_i,\Delta_o)$ and let $\Gamma$ be its defining
comparison tetrahedron. The ordered faces of the tetrahedra used below are
\begin{equation}\label{eq:front-shells}
\begin{array}{c|cccc}
 &d_0&d_1&d_2&d_3\\ \hline
 S &F&\rho_{P_0}&\Delta_o&\Delta_i\\
 \Gamma &\rho_Q&\Theta&\Delta_o&\Delta_i\\
 \Upsilon_{\mathrm s}&\rho_Q&\pi_{\mathrm s}&\tau_{p,Q}&\Delta_o\\
 \Upsilon_{\mathrm l}&\rho_Q&\pi_{\mathrm l}&\tau_{p,Q}&\Delta_i
\end{array}
\end{equation}
The tetrahedra $S$ and $\Gamma$ are chosen fillers. The last two rows
are boundaries, and their six edge overlaps agree. Indeed $\rho_Q$ has
faces $(e_y,Q,Q)$, each route has faces $(e_y,P_4,P_0)$, the triangle
$\tau_{p,Q}$ has faces $(Q,P_4,p)$, and each back triangle has faces
$(Q,P_0,p)$. These two rows are uniform boundaries on the four-edge
spine, so Proposition~\ref{prop:cone} supplies tetrahedra
$\Upsilon_{\mathrm s}$ and $\Upsilon_{\mathrm l}$ with these faces,
without either seed. We fix such tetrahedra for the following two
constructions.

\begin{lemma}[Front contraction and pentagon witnesses]\label{lem:front-conversion}
Given the tetrahedra in \eqref{eq:front-shells}, a witness
$\Xi_{\mathrm{pent}}\in\PathThree_K(\pi_{\mathrm s},\pi_{\mathrm l})$
yields a witness $\Xi_{\mathrm{front}}\in\PathThree_K(F,\rho_Q)$.
Conversely, such a $\Xi_{\mathrm{front}}$ yields a
$\Xi_{\mathrm{pent}}$.
\end{lemma}
\begin{proof}
Write $j(\alpha)=s_1\alpha$ and $\epsb=\varepsilon_y$. In each row below,
the entries are the faces of a $4$-simplex in increasing index order.
Starting from $\Xi_{\mathrm{pent}}$, construct the faces in the last
column from top to bottom, each as the missing face of a chosen filler
of the $4$-dimensional horn formed by the other four entries.
\[
\begin{array}{c|ccccc|c}
 &0&1&2&3&4&\text{face to construct}\\ \hline
 1 &j(\rho_Q)&\Sigma_1&\Upsilon_{\mathrm s}&\Upsilon_{\mathrm l}&\Gamma&1:\ \Sigma_1\\
 2 &j(\epsb)&\Sigma_1&j(\pi_{\mathrm s})&\Xi_{\mathrm{pent}}&\Sigma_2&4:\ \Sigma_2\\
 3 &\Xi_{\mathrm{front}}&\Sigma_2&\Gamma&S&s_2\Delta_i&0:\ \Xi_{\mathrm{front}}
\end{array}
\]
The degeneracy identities give
$\partial j(\pi_{\mathrm s})=(\epsb,\pi_{\mathrm s},\pi_{\mathrm s},\rho_{P_0})$,
$\partial j(\rho_Q)=(\epsb,\rho_Q,\rho_Q,\rho_Q)$,
$\partial j(\epsb)=(\epsb,\epsb,\epsb,\epsb)$ and
$\partial(s_2\Delta_i)=(\rho_Q,\rho_{P_0},\Delta_i,\Delta_i)$.
For a row with entries $T_0,\ldots,T_4$, the six known overlaps
$d_iT_j=d_{j-1}T_i$ have the following common values, in lexicographic
order of the pairs of known indices. The last column is the boundary of
the missing face, obtained from the simplicial identities.
\[
\begin{array}{c|c|c}
 &\text{six overlaps}&\text{boundary obtained}\\ \hline
 1&\rho_Q,\rho_Q,\rho_Q,\tau_{p,Q},\Delta_o,\Delta_i&(\epsb,\pi_{\mathrm s},\pi_{\mathrm l},\Theta)\\
 2&\epsb,\epsb,\epsb,\pi_{\mathrm s},\pi_{\mathrm l},\pi_{\mathrm s}&(\epsb,\Theta,\rho_{P_0},\rho_{P_0})\\
 3&\Theta,\rho_{P_0},\rho_{P_0},\Delta_o,\Delta_i,\Delta_i&(\epsb,\rho_Q,F,\rho_Q)
\end{array}
\]
The last missing face is therefore a contraction of the original $F$.
Its four faces are $d_0\Sigma_2,d_0\Gamma,d_0S,d_0s_2\Delta_i$.
For the converse, construct $\Sigma_1$ as before. Fill row~3 with
index~1 missing, using the given $\Xi_{\mathrm{front}}$, and then row~2
with index~3 missing. The two lists of overlaps are
$(\rho_Q,F,\rho_Q,\Delta_o,\Delta_i,\Delta_i)$ and
$(\epsb,\epsb,\epsb,\pi_{\mathrm s},\Theta,\rho_{P_0})$, and the
resulting boundaries are $(\epsb,\Theta,\rho_{P_0},\rho_{P_0})$ and
$(\epsb,\pi_{\mathrm l},\pi_{\mathrm s},\rho_{P_0})$. Each step needs only a
horn filler. With the tetrahedra of \eqref{eq:front-shells} fixed,
these are constructions in both directions. We do not claim that the
two constructions are mutually inverse, or that any of the witnesses is
unique.
\end{proof}

\section{Horn interfaces with extra facets}\label{app:lean}

The archive \cite{lean-archive} records a Lean development of the
semantics motivating the two seeds. To state what a transfer to a
particular implementation requires, consider a horn represented by a
list of facets that may contain entries beyond the specified faces.
We assume that these extra entries are unconstrained simplices of the
same dimension as the faces. Ignoring them recovers ordinary horn
filling. If the filler consults them, a strict map must preserve its
value on the entire decorated horn. This is the situation of
Example~\ref{ex:families}\,\textup{(c)}.

\begin{corollary}[Fillers that depend on extra facets]\label{cor:decorated}
Let $\mathcal J$ be the family of decorated horn inclusions of
Example~\ref{ex:families}\,\textup{(c)}, for arbitrary sets
$\mathcal E_n$.
\begin{enumerate}[label=\textup{(\roman*)},leftmargin=2.4em,itemsep=0.1em]
\item Every uniform boundary on a weakly contractible input shape has a
 natural filler for $\mathcal J$-algebras and their strict maps, and
 its natural fillers form a contractible Kan complex.
\item Suppose that each recipe of Section~\ref{sec:recipes} is carried
 out in $\mathcal J$-algebras by replacing every chosen horn filler by
 the chosen extension of a decorated horn, and that the extra facets of
 this decorated horn are obtained from the inputs and from previously
 constructed simplices by faces and degeneracies. Then
 \eqref{eq:seed-boundaries}, \eqref{eq:front-input} and
 \eqref{eq:pent-input} are uniform boundaries on the input shapes of
 Theorem~\ref{thm:natural-seeds}. Each has a contractible Kan complex
 of natural fillers for $\mathcal J$-algebras and strict maps.
\end{enumerate}
\end{corollary}
\begin{proof}
(i) The family is of Kan type by Example~\ref{ex:families}, so
Proposition~\ref{prop:free} and Theorem~\ref{thm:principle} apply to
it. In the proof of Proposition~\ref{prop:free} the cardinal $\kappa$
must exceed the number of nondegenerate simplices of each domain
$\Lambda^n_k\amalg\mathrm{Dec}_n$. If every $\mathcal E_n$ is
countable, the first uncountable cardinal will do.

(ii) By induction on the steps of a recipe, every intermediate simplex
is defined on the universal input $\iota_A$ in $\UU\FF A$. At each step
the horn part of the decorated horn is compatible by the same face
identities as in Section~\ref{sec:recipes}, because the chosen
extension of a decorated horn restricts to a filler of its horn part
and these identities involve only the faces of the simplices. The extra
facets are subject to no compatibility condition, and by hypothesis
they are simplices of $\UU\FF A$ already constructed. The three
boundaries are therefore maps $\partial\Delta^3\to\UU\FF A$, and their
values at $(K,x)$ are the boundaries computed by the same recipes in
$K$, because the strict map $\bar x$ preserves faces, degeneracies and
chosen extensions. The input shapes are those of
Theorem~\ref{thm:natural-seeds}, and (i) applies.
\end{proof}

To identify an implementation with these operations one must also
match its bracketing, its missing-face indices and its choice of $F$.
The corollary is a mathematical criterion for that comparison. We
make no claim of machine verification of the extension theorem.

\section{The Kleisli argument and the two-point space}\label{app:kleisli}
The paragraph preceding \cite[Theorem~4.1, p.~28]{domain-equations}
infers from the existence of an initial object in $\Fun(A,PB)$ that
every morphism space in it is contractible or empty. We give a
counterexample to this inference and state separately the hypothesis
needed for a conclusion about the theorem. We take spaces in a fixed
universe and work in a larger universe for their category.

\begin{proposition}[Automorphisms obstruct the order hypothesis]\label{prop:core-aut}
Let $\mathcal C$ be an $\infty$-category with largest Kan complex
$\mathcal C^{\simeq}$, and let $X$ be an object whose automorphism
group $\Aut_{h\mathcal C}(X)$ in the homotopy category is nontrivial.
\begin{enumerate}[label=\textup{(\roman*)},leftmargin=2.4em,itemsep=0.1em]
\item The space of morphisms $\mathcal C(X,X)$ is nonempty and not
 connected. In particular the pair
 $\mathcal C^{\simeq}\subseteq\mathcal C$ does not satisfy
 \eqref{eq:hpo}.
\item $\pi_1(|\mathcal C^{\simeq}|,X)\cong\Aut_{h\mathcal C}(X)$.
 Consequently no Kan complex homotopy equivalent to
 $\mathcal C^{\simeq}$ satisfies \eqref{eq:hpo} for any
 $\infty$-category containing it as its largest Kan complex.
\end{enumerate}
\end{proposition}
\begin{proof}
(i) By the argument of Step~2 in the proof of
Proposition~\ref{prop:hpo-discrete}, two vertices of $\mathcal C(X,X)$ in the same connected
component are edges $X\to X$ with the same class in $h\mathcal C$. A
representative of a nonidentity automorphism and the degenerate edge at
$X$ therefore lie in different components.

(ii) By Step~1 of the same proof, $\mathcal C^{\simeq}$ consists of the
simplices whose edges are isomorphisms. The fundamental group of a Kan
complex $L$ at a vertex is the group of endomorphisms of that vertex in
the homotopy category of $L$
\cite[Tags~003V, 0040 and~0049]{kerodon}. The edges $X\to X$ of
$\mathcal C^{\simeq}$ are the isomorphisms $X\to X$ of $\mathcal C$. A
triangle of $\mathcal C$ that witnesses a homotopy between two of them,
or a composition of two of them, has invertible edges and so lies in
$\mathcal C^{\simeq}$. Hence the endomorphisms of $X$ in the homotopy
category of $\mathcal C^{\simeq}$ form the group $\Aut_{h\mathcal C}(X)$.
A homotopy equivalence preserves fundamental groups, so the last
statement follows from Proposition~\ref{prop:hpo-discrete}.
\end{proof}

Now consider the Kleisli $\infty$-category $\mathrm{Kl}(P)$ of the
presheaf construction $PA=\Fun(A^{\mathrm{op}},\Spc)$, where $\Spc$ is
the $\infty$-category of spaces
\cite[Definition~2.12, p.~11, and Example~2.4, p.~19]{domain-equations}.
Its morphism spaces are defined by
$\mathrm{Kl}(P)(A,B):=\mathrm{CAT}_\infty(A,PB)$
\cite[Definition~2.29, p.~19]{domain-equations}, and
\cite[Theorem~4.1, p.~28]{domain-equations} states that
$\mathrm{Kl}(P)$ is a $0$-$\infty$-category. Condition~1 of
\cite[Definition~3.2, p.~22]{domain-equations} requires every
$\mathrm{Kl}(P)(A,B)$ to be a c.h.p.o.

\paragraph{The inference about the ambient category.}
Take $A=B=\Delta^0$. Then
$\Fun(\Delta^0,P\Delta^0)\cong P\Delta^0\cong\Spc$. Let $X$ be the
discrete Kan complex with two points, regarded as an object of $\Spc$.
The empty space is initial. Since $X$ is the coproduct of two points,
$\Spc(X,X)\simeq X\times X$ has four components.
Thus the inference fails for $F=G=X$. Initiality controls only maps
out of the initial object.

\paragraph{The conditional consequence for the Kleisli theorem.}
The two bijections of $X$ give $\Aut_{h\Spc}(X)\cong\mathbb Z/2$.
By Proposition~\ref{prop:core-aut}\,\textup{(ii)}, the largest Kan complex $\Spc^{\simeq}$ of
$\Fun(\Delta^0,P\Delta^0)$ has fundamental group $\mathbb Z/2$ at $X$,
so it is not an h.p.o.\ with respect to any ambient $\infty$-category.
The transposition survives in the core because it is invertible. Under the equivalence of
\cite[Example~2.4, p.~19]{domain-equations}, the corresponding
colimit-preserving functor is $Y\mapsto X\times Y$. Indeed it is a
left adjoint and takes the representable point to $X$. The transposition induces a nonidentity
automorphism of this functor, as is seen by evaluating it at the
one-point space. This describes the same obstruction on the
colimit-preserving functor side when the mapping spaces are interpreted
as functor cores.

Specifically, assume a homotopy equivalence
\[
 \mathrm{Kl}(P)(\Delta^0,\Delta^0)
    \simeq \Fun(\Delta^0,P\Delta^0)^{\simeq}.
\]
Then the left side has a nontrivial fundamental group at the
corresponding point. By Proposition~\ref{prop:hpo-discrete} it cannot
be a c.h.p.o.\ in the sense of
\cite[Definitions~2.30--2.31, p.~20]{domain-equations}.
Under this identification condition~1 fails, so Theorem~4.1 cannot
hold in that interpretation. The inclusion on p.~28 alone does not
imply the displayed equivalence. Notation~2.4
\cite[p.~15]{domain-equations} names $\mathrm{CAT}_\infty$ without
specifying a construction there. We draw no conclusion for a different
choice of morphism spaces.

\end{document}